\documentclass[11pt]{article}
\usepackage[T1]{fontenc}
\usepackage[utf8]{inputenc}
\usepackage{lmodern}
\usepackage{microtype}
\usepackage[letterpaper,margin=1in,headheight=14pt]{geometry}
\usepackage{amsmath,amssymb,mathtools,amsthm,mathrsfs}
\usepackage{array,booktabs,enumitem}
\newcolumntype{L}[1]{>{\raggedright\arraybackslash}p{#1}}
\usepackage{tikz}
\usetikzlibrary{arrows.meta,calc,positioning}
\definecolor{stripblue}{HTML}{126185}
\definecolor{striprust}{HTML}{BE5628}
\usepackage[hidelinks,bookmarksnumbered=true,bookmarksdepth=2]{hyperref}
\hypersetup{
 pdftitle={FLcounterexampleLong. The continuous Hilbert-transform construction},
 pdfsubject={A continuous counterpart of the dyadic projected embedding and commutator lemma}}
\allowdisplaybreaks[2]
\numberwithin{equation}{section}
\newtheorem{theorem}{Theorem}[section]
\newtheorem{lemma}[theorem]{Lemma}
\newtheorem{proposition}[theorem]{Proposition}
\newtheorem{corollary}[theorem]{Corollary}
\theoremstyle{definition}

\theoremstyle{remark}

\newcommand{\one}{\mathbf{1}}

\newcommand{\BMO}{\mathrm{BMO}}
\title{\LARGE Strips and iterated commutators 2\\[0.32em]
       \large The continuous Hilbert-transform construction\\[0.3em]
       \normalsize A companion to the dyadic file \emph{Strips and iterated commutators}}
       \author{Komla Domelevo\textsuperscript{1}\qquad
        Stefanie Petermichl\textsuperscript{1}\qquad
        Alexander Volberg\textsuperscript{2}\\[0.4em]
        \small\textsuperscript{1}University of W\"urzburg\qquad
        \textsuperscript{2}Michigan State University}
\date{}
\begin{document}\pagecolor{white}
\maketitle
\vspace{-3em}
\begin{abstract}
This file isolates and reorganizes the continuous part of the construction.
The reverse-ordered tree, the path tests, and the packing lemma are imported
from the dyadic companion \emph{Strips and iterated commutators}.  The new analytic
steps are arranged to imitate the dyadic proof as closely as possible.
Proposition~\ref{aemb:prop} has the same local-plus-global form as dyadic
Proposition~11.1: one projected strip identity is promoted to a uniform
whole-tree embedding.  Lemma~\ref{car:lemma} then follows the four steps of
dyadic Lemma~12.1, including an explicit table showing which equal-sign
projection is used on each low factor.  The remaining sections pass from
the product of circles to the plane, construct real Schwartz symbols,
compute their Meyer-wavelet coefficients, and prove that the
Chang--Fefferman product BMO norm becomes arbitrarily large while the
repeated Hilbert-transform commutator stays uniformly bounded.
\end{abstract}

\section*{Chronology, priority, and the purpose of this exposition}
\addcontentsline{toc}{section}{Chronology, priority, and the purpose of this exposition}
It is important to record the chronology clearly.  The present file was
conceived and developed \emph{without knowledge} of the preprint of
A.~Limani, K.-M.~Perfekt and E.~Rydhe \cite{LPR}, submitted to arXiv on
December 15, 2026.  Our route arose independently by elaborating the strip
constructions in our earlier counterexamples---in particular the
frequency-strip example of \cite[\S10]{HTV}, the dyadic and continuous examples in \cite{ADPP} 
and the multiscale dyadic strip
construction of \cite{DYAD}. Indeed, this idea for a counter example manifested through attempts to solve the question positively, gaining experience over many years. The obstructions are phrased in the before mentioned manuscripts. Indeed, the preprint \cite{ADPP} contains as a blue print the dyadic and continuous raw blue prints, that the expert can transform into a corresponding Carleson type set. This looks particularly familiar in the dyadic case, which is why we chose this route. The calculations in several parameters can be quite demanding, but with just two articles available, \cite{FL} and \cite{ADPP} and these instructions, chatGPT's Astra 6.3 model executed the calculations within a few minutes, in a blind experiment, with no additional exterior access. In this second part of the note, we ask how the projected embedding and the four-step commutator argument could be reproduced for $H_1H_2$, while staying close to the dyadic framework.

Nevertheless, the preprint \cite{LPR} was the first public announcement in its 
preliminary form, of the decisive bidisc counterexample and of its consequences for the bidisc
Nehari problem, product BMO, and weak factorization, which we gladly acknowledge.  

Only after the main architecture of the present plan had been clear to us did we learn of their paper and read it.  
That reading did not diminish
our sense that a detailed account was needed; on the contrary, it increased
it.  Their preliminary announcement is remarkably compressed and
technically demanding, and we found it very difficult to reconstruct all of
the mechanisms from that text alone.  This observation is not intended as a
criticism of their important work: an announcement may properly emphasize
the new result and its main architecture rather than expand every
intermediate argument.  It explains instead why our file proceeds so
slowly.  We spell out the reverse-ordered tree, the projected strip
identity, the whole-tree embedding, every sign choice in the commutator,
and the passage from the angular model to the plane.  We hope that this
independently developed strip-based account complements \cite{LPR} and
helps make the result they first announced more accessible. The attentive reader will also 
appreciate section 4 of \cite{ADPP}. 

\section*{Reading alongside the dyadic companion}
\pdfbookmark[1]{Reading alongside the dyadic companion}{reading}
The notation and all combinatorial facts are inherited from \cite{DYAD}.
The continuous proof begins at the point where the dyadic proof uses its
projected embedding.  The following table is the intended reading map.

\begin{center}
\small
\setlength{\tabcolsep}{5pt}
\renewcommand{\arraystretch}{1.25}
\begin{tabular}{@{}L{0.25\textwidth}L{0.29\textwidth}L{0.34\textwidth}@{}}
\toprule
\textbf{Dyadic companion} & \textbf{Continuous replacement} & \textbf{Role}\\
\midrule
Proposition 11.1 & Proposition~\ref{aemb:prop} & one projected strip and the whole-tree embedding\\
Lemma 12.1 & Lemma~\ref{car:lemma} & sign selection and the low/carrier decomposition\\
Proposition 12.2 & angular and planar bounds & uniform commutator bound\\
Haar coefficient calculation & Sections~\ref{wav:start}--\ref{wav:normsection} & Meyer-wavelet BMO norms\\
unit-weight test & Sections~\ref{test:start}--\ref{end:section} & one-input ratio and final comparison\\
\bottomrule
\end{tabular}
\end{center}

\textbf{The decisive local comparison.}
In the dyadic proof, Proposition~11.1 gives
$\|P^S(W_vh)\|_2\le\sqrt2\,p\|h\|_2$.
Here the angular strip gives the exact formula
$P(W_v^\circ h)=pPh$.  This exact identity is then used at precisely the
same place: it kills the cross term when a new vertex is exposed.

\textbf{The decisive commutator comparison.}
Step~4 of dyadic Lemma~12.1 asks which of $P^S_{++}$ and $P^S_{--}$
stands in front of a low factor.  The table in the proof of
Lemma~\ref{car:lemma} answers the identical question for $Q_{++}$ and
$Q_{--}$.  The carrier variables are introduced solely to make the two
coordinate signs reverse together.

\clearpage
\begingroup
\setlength{\parskip}{0pt}
\tableofcontents
\endgroup
\clearpage
\setcounter{section}{12}
\section{From the sibling shift to the Hilbert transform}
\label{ang:start}

\subsection{The dyadic data that are kept unchanged}
\label{cont:dyadic-data}

This file is the continuous companion to \cite{DYAD}.  We do not rebuild
therefore the tree, the reverse ordering of its two lists, or the packing
argument.  We recall them here in a form sufficient for every later
calculation.  This also fixes the dictionary between the two proofs.

Let $n\ge2$, let $q=2^d\ge n^2$, and put $p=1/q$.  Let $\mathcal V$ be
the full rooted $q$-ary tree with levels $1,\ldots,n$, and let
$\mathcal L$ be its set of leaves.  The children of every nonterminal
vertex are labelled
\begin{equation}
 0,1,\ldots,q-1.
 \label{eq:first-child-labels}
\end{equation}
The horizontal list is the depth-first preorder in increasing child order;
the vertical list is the depth-first preorder in decreasing child order.
Thus an ancestor precedes its descendant in both lists, while two
incomparable vertices occur in opposite orders.  For a leaf $k$, the path
from the root to $k$, with both endpoints included, is denoted by $[k]$.
It has exactly $n$ vertices.

At every vertex there is a Bernoulli test of success probability $z$.
For $F\subset\mathcal L$, let $U_F$ be the event that at least one path in
$F$ survives all of its tests.  For real weights $a=(a_k)_{k\in\mathcal L}$
put
\begin{equation}
 A=\max_{k\in\mathcal L}|a_k|,
 \qquad
 \rho_z(a)=\max_{\varnothing\ne F\subset\mathcal L}
 \frac{z^n\sum_{k\in F}|a_k|^2}{\mathbb P_z(U_F)}.
 \label{cont:rho}
\end{equation}
The packing lemma from \cite[Section~7]{DYAD} will be used repeatedly.
We record exactly the form needed below.

\begin{lemma}[Packing lemma imported from the dyadic construction]
\label{intro:pack}
Suppose that, for every leaf $k$, a rectangle tiling determines the tests
on $[k]$, and that conditional on any such tile the off-path tests are
independent Bernoulli variables of parameter $z$.  If $E_k$ is the union
of the successful $k$-tiles contained in a measurable set $\Omega$, then
\begin{equation}
 \sum_{k\in\mathcal L}|a_k|^2|E_k|
 \le \rho_z(a)|\Omega|.
 \label{cont:packing}
\end{equation}
For a family $F$ maximizing \eqref{cont:rho}, equality holds for the union
of the surviving paths in $F$.
\end{lemma}

For unit weights define
\begin{equation}
 r_1=1,
 \qquad
 r_{j+1}=1-(1-pr_j)^q.
 \label{cont:r}
\end{equation}
Then the union of all surviving leaves has probability $pr_n$,
\begin{equation}
 \rho_p(\mathbf 1)=\frac1{r_n},
 \qquad
 \frac1{r_n}\sim\frac n2.
 \label{cont:rho-unit}
\end{equation}
These statements, including the asymptotic, are proved in
\cite[Sections~9--10]{DYAD}.

The conditional expectations used in both constructions have the same
meaning.  In one coordinate, $D_v^x$ retains the prefix strictly before
the position of $v$, whereas $L_v^x$ retains the prefix through $v$;
define the vertical versions similarly.  In the dyadic proof one writes
\begin{align}
 D_v&=D_v^xD_v^y, \label{emb:D}\\
 L_k&=L_k^xL_k^y. \label{emb:L}
\end{align}
The angular proof will use the same letters on a product of circles.

\subsection{The two dyadic statements to be imitated}
\label{cont:two-dyadic-statements}

Let $S$ be the odd sibling shift and let $m_k$ be the indicator that all
comparisons on $[k]$ succeed.  The local and global assertions of
\cite[Proposition~11.1]{DYAD} are
\begin{equation}
 \|P(W_vh)\|_2\le \sqrt2\,p\|h\|_2
 \quad(D_vh=h),
 \label{emb:strip}
\end{equation}
for $P=P^S_{++}$ or $P=P^S_{--}$, and
\begin{equation}
 \sum_{k\in\mathcal L}\|m_kL_kPf\|_2^2\le K_S\|f\|_2^2,
 \qquad K_S<8.
 \label{cont:dyadic-embedding}
\end{equation}
Before projection, $\|W_vh\|_2=\sqrt p\|h\|_2$; thus
\eqref{emb:strip} gains one additional factor of order $\sqrt p$.

The corresponding dyadic commutator lemma is
\cite[Lemma~12.1]{DYAD}.  In its notation a real symbol is written
$b=\sum_k a_k(U_k+\overline{U_k})$.  The proof splits the two functions
at the leaf into low and band pieces, estimates the band--band term by
orthogonality, and applies \eqref{cont:dyadic-embedding} to the two terms
with one low factor.  Its decisive Step~4 identifies, from the signs of
the input, whether $P^S_{++}$ or $P^S_{--}$ must be put in front of the
low factor.  The resulting estimate is
\begin{equation}
 \|C_b^S\|\le4(2+2c\sqrt{K_S})A.
 \label{cont:dyadic-lemma}
\end{equation}
Sections~\ref{aemb:start} and~\ref{car:start} below follow this order
literally: local projected strip estimate, whole-tree embedding, sign
selection, decomposition at a leaf, and finally Cauchy--Schwarz.

For reference, the dyadic symbol $b_a$ of \cite[Section~4]{DYAD} satisfies
\begin{equation}
 4A\le\|C^S_{b_a}\|\le24A.
 \label{sib:bounds}
\end{equation}
For unit weights $b_n=b_{\mathbf 1}$,
\begin{equation}
 \|b_n\|_{\mathrm{BMO}_{\mathrm{prod}}^d}^2=\frac1{r_n},
 \qquad
 \frac{\|C^S_{b_n}b_n\|_2^2}{\|b_n\|_2^2}
 =4+\frac{2(n+1)}q.
 \label{sib:test}
\end{equation}
We shall compare these quantities with their continuous counterparts in
Section~\ref{end:section}.

\subsection{Hilbert signs, commutator blocks, and the motivating strip}
\label{strip:section}

We use the Fourier convention $e(t)=\exp(2\pi i t)$.  The Hilbert
transform has multiplier
\begin{equation}
 \widehat{Hf}(\xi)=-i\operatorname{sgn}(\xi)\widehat f(\xi).
 \label{intro:H}
\end{equation}
For $T=S$, $H$, or the angular transform introduced later, put
\begin{equation}
 P^T_{\sigma\tau}
 =\tfrac14(\mathrm{Id}-i\sigma T_1)
          (\mathrm{Id}-i\tau T_2),
 \qquad \sigma,\tau\in\{-1,1\}.
 \label{sib:joint}
\end{equation}
The range of $P^T_{\sigma\tau}$ consists of functions with
$T_1f=i\sigma f$ and $T_2f=i\tau f$.

For a bounded symbol $b$, commuting twice multiplies the matrix entry
from input signs $(\alpha,\beta)$ to output signs $(\sigma,\tau)$ by
\begin{equation}
 (i\alpha-i\sigma)(i\beta-i\tau)
 =i(\alpha-\sigma)i(\beta-\tau).
 \label{sib:scalar}
\end{equation}
It vanishes unless both signs reverse.  Consequently
\begin{equation}
 P^T_{\sigma\tau}C_b^T
 =-4\sigma\tau P^T_{\sigma\tau}M_bP^T_{-\sigma,-\tau},
 \label{sib:block}
\end{equation}
whence
\begin{equation}
 \|C_b^T\|
 =4\max_{\sigma,\tau}
   \|P^T_{\sigma\tau}M_bP^T_{-\sigma,-\tau}\|.
 \label{sib:blocknorm}
\end{equation}
These identities are the common algebraic skeleton of the dyadic and
continuous arguments.

The geometric motivation is the thin diagonal strip
\begin{equation}
 V_\varepsilon=\{(x,y):|x-y|<\varepsilon,\ |y|<1\},
 \qquad f_\varepsilon=\mathbf 1_{V_\varepsilon},
\end{equation}
for which, with $\mathbb H=H_1H_2$,
\begin{equation}
 \frac{\|(\mathbb H-\mathrm{Id})f_\varepsilon\|_2}
      {\|f_\varepsilon\|_2}\longrightarrow0.
 \label{intro:strip}
\end{equation}
Thus a narrow strip is an almost eigenfunction for the eigenvalue $+1$.
The angular strip below makes the relevant projection identity exact.

We shall also refer at the end to the estimate challenged in
\cite[Section~10]{HTV}, namely
\begin{equation}
 \|\varphi\|_2\lesssim\|P_{++}\varphi\|_2
 \label{strip:claim}
\end{equation}
for the special nonnegative functions considered there.  Here the
subscripts are frequency signs.  Finally, if $G$ has positive frequency
in both coordinates and $B=G+\overline G$, the opposite-block rule gives
\begin{equation}
 P_+C_B^H B=-4P_+|G|^2,
 \qquad
 \|C_B^H B\|_2^2=32\|P_+|G|^2\|_2^2.
 \label{strip:both}
\end{equation}
Section~\ref{test:start} will apply this identity to the constructed
symbol.

\subsection{The product and rectangular BMO seminorms}

For the real orthonormal tensor wavelet basis $(v_R)$ constructed in
Section~\ref{wav:start}, and an open set $\Omega$ of finite positive
measure, put
\begin{equation}
 B_\Omega=\sum_{R\subset\Omega}\langle B,v_R\rangle v_R.
\end{equation}
The squared Chang--Fefferman product and rectangular seminorms used in
this file are
\begin{equation}
 \|B\|_{\mathrm{BMO}_{\mathrm{prod}}}^2
 =\sup_{\Omega}\frac{\|B_\Omega\|_2^2}{|\Omega|},
 \qquad
 \|B\|_{\mathrm{BMO}_{\mathrm{rect}}}^2
 =\sup_Q\frac{\|B_Q\|_2^2}{|Q|},
 \label{cont:BMO-defs}
\end{equation}
where $Q$ ranges over axis-parallel rectangles.  The repeated Hilbert
commutator is
\begin{equation}
 C_B^H=[[M_B,H_1],H_2].
 \label{cont:commutator}
\end{equation}

\subsection{Why a comparison of the one-variable norms is insufficient}

Domelevo and Petermichl prove a comparison in one variable
\cite[Theorem~2.1]{DP}. In our notation their estimate is
\begin{equation}
 \|H\|_{L^{p_0}(\mathbb R;X)\to L^{p_0}(\mathbb R;X)}
 \le
 \|S\|_{L^{p_0}(\mathbb R;X)\to L^{p_0}(\mathbb R;X)},
 \qquad 1<p_0<\infty .
 \label{ang:DP}
\end{equation}
Here $S$ is their $\mathcal S_0$. The exponent $p_0$ is unrelated to the probability
$p=1/q$. In this comparison $X$ is a Banach space, a normed vector space in which every Cauchy sequence converges. The $L^{p_0}$ norm of
an $X$-valued function is the scalar $L^{p_0}$ norm of its pointwise $X$-norm.

The hypothesis on $X$ is called UMD, short for \emph{unconditional martingale
differences}. To recall its meaning, suppose we reveal information in stages.
A martingale difference $d_j$ is known at stage $j$ and has conditional mean
zero given the information at stage $j-1$. The UMD property says that, for
some $1<u<\infty$, there is a constant $C$ such that for every finite sequence
of such $X$-valued differences in $L^u$ and every choice of signs,
\begin{equation}
 \left\|\sum_j \epsilon_j d_j\right\|_{L^u(X)}
 \le C\left\|\sum_j d_j\right\|_{L^u(X)},
 \qquad \epsilon_j\in\{-1,1\}.
 \label{ang:UMD}
\end{equation}
We will work in scalar $L^2$. Why does the comparison
\eqref{ang:DP} leave a question about the commutator?
One of the four terms in its pairing is
\begin{equation}
 \int b\,(H_1H_2 f)\,\overline{h}.
 \label{ang:exampleterm}
\end{equation}
Its value depends on how three functions meet at the \emph{same point}.
Knowing the norm of each factor separately does not determine this
integral. We will first put a pair of independent circle coordinates at
each vertex. In that setting we can tell exactly which Fourier modes of
the symbol connect a given input to a given output. The order of the
coordinates determines the signs, as in \cite[\S6]{DP}.

There are two steps in passing to the plane. First we prove a bound for
all inputs and outputs on the product of circles. Then we show that the
bound survives the substitution of widely separated planar frequencies,
up to an arbitrarily small error. The second step must allow the test
functions to depend on the frequencies we choose.

\subsection{What we want to obtain on the plane}

A real Schwartz function on $\mathbb R^2$ is a real-valued smooth function
$B$ satisfying
\begin{equation}
 \sup_{(x,y)\in\mathbb R^2}
 (1+|x|+|y|)^m
 \left|\partial_x^u\partial_y^v B(x,y)\right|<\infty,
 \quad m,u,v\in\{0,1,2,\ldots\}.
 \label{ang:schwartz}
\end{equation}
Thus the function and each of its derivatives decay faster than any fixed
inverse power at infinity.

Keep the tree, its leaf weights $a=(a_k)_{k\in\mathcal L}$, the maximum
$A=\max_{k\in\mathcal L}|a_k|$ and the packing quantity $\rho_p(a)$ from the
dyadic calculation. On the plane the BMO norms will use a specific
orthonormal wavelet basis $(v_R)$ constructed below. For an open set $V$,
the cut $(B)_V$ means that we keep exactly the terms whose indexing
rectangles lie in $V$, giving
\begin{equation}
 (B)_V=\sum_{R\subset V}\langle B,v_R\rangle v_R .
 \label{ang:cut}
\end{equation}
In particular, the operation is defined on the coefficients. The wavelet
$v_R$ may have nonzero values outside $R$.

\begin{theorem}[Planar construction, strengthening Theorem~5.1 of \cite{DYAD}]
\label{ang:main}
For every tree under consideration one can choose a real linear map
$a\mapsto B_a$ into the real Schwartz functions on $\mathbb R^2$ such that
\begin{equation}
 \frac12 A\le \|C^H_{B_a}\|\le 64A\le 16\|C^S_{b_a}\|.
 \label{ang:plane}
\end{equation}
The choices can be made so that, as $n\to\infty$, uniformly in the weights,
\begin{equation}
 \|B_a\|_{\mathrm{BMO}_{\mathrm{prod}}}^2
  =(1+o(1))\,\frac{\rho_p(a)}4,\qquad
 \|B_a\|_{\mathrm{BMO}_{\mathrm{rect}}}^2
  =(1+o(1))\,\frac{A^2}4 .
 \label{ang:planebmo}
\end{equation}
For the vector $\mathbf 1$ of unit weights put $B_n=B_{\mathbf 1}$.
There are open sets $V_n$ of finite positive measure such that, with
$F_n=(B_n)_{V_n}$,
\begin{equation}
 \frac{\|F_n\|_2^2}{|V_n|}
   =(1-o(1))\|B_n\|_{\mathrm{BMO}_{\mathrm{prod}}}^2,
 \qquad
 \|B_n-F_n\|_2=o(\|B_n\|_2).
 \label{ang:planecut}
\end{equation}
Moreover,
\begin{equation}
 \lim_{n\to\infty}\frac{\|C^H_{B_n}B_n\|_2^2}{\|B_n\|_2^2}
 =
 \lim_{n\to\infty}\frac{\|C^H_{B_n}F_n\|_2^2}{\|F_n\|_2^2}
 =\frac12 .
 \label{ang:planetests}
\end{equation}
\end{theorem}

Real linearity means that the functions assigned to the individual leaves
are chosen once for a given tree. We may then vary all the real coefficients
$a_k$. Uniformity in \eqref{ang:planebmo} means that the relative errors
for nonzero $a$ are bounded by a single quantity tending to zero, independently
of $a$. For $a=0$ both sides vanish. In \eqref{ang:planetests} we change
the input from $B_n$ to $F_n$ while keeping the symbol $B_n$ fixed.

The last inequality of \eqref{ang:plane} follows from
$4A\le\|C^S_{b_a}\|$ in \eqref{sib:bounds}. Theorem~5.1 of \cite{DYAD}
gives $84A$ as the planar upper bound. To see where the improvement
comes from, follow the constants from the angular estimate
\eqref{ang:bound} through smoothing \eqref{tr:smoothed-bound},
periodization \eqref{tr:periodic-bound} and localization \eqref{tr:final}.
We keep the tree fixed during these steps.

\subsection{Adding one angular variable at a time}

Write $\mathbb T=\mathbb R/\mathbb Z$. We represent a point of the circle
by its unique coordinate in $[0,1)$, measured in turns. Subtraction on
$\mathbb T$ means taking the fractional part of the ordinary difference.
We give the circle Lebesgue measure of total mass one and write
\begin{equation}
 e(t)=\exp(2\pi i t),\qquad t\in\mathbb T .
 \label{ang:char}
\end{equation}

Start with the H-list and the V-list. Insert a new position immediately
after each leaf in each list. We call this the \emph{carrier} of that
leaf because it supplies the sine oscillation. Put a further position,
numbered $0$, at the beginning of each list. This will supply a factor
that restricts the region where we use the construction. The other
positions are numbered $1,\ldots,r$ in their respective orders, where
\begin{equation}
 r=|\mathcal V|+|\mathcal L|=\sum_{j=0}^{n-1}q^j+q^{n-1}.
 \label{ang:positions}
\end{equation}
Here $\mathcal V$ is the set of all vertices. The two enlarged lists have
the same length. A given vertex may occupy very different positions in them.

For example, take $n=2$, $q=4$, call the root $o$, and name the four
leaves $k_0,\ldots,k_3$ in horizontal order. Denote the initial position
by $\ast$, the root by $o$ and each carrier by a prime. The lists become
\begin{align}
 &(\ast,o,k_0,k'_0,k_1,k'_1,k_2,k'_2,k_3,k'_3),
 \label{ang:listex1}\\
 &(\ast,o,k_3,k'_3,k_2,k'_2,k_1,k'_1,k_0,k'_0).
 \label{ang:listex2}
\end{align}
The two positions of $k_0$ are $2$ and $8$. Its carriers are at $3$ and
$9$. In each list the carrier comes after both tests on the path to $k_0$.

Give the positions in the two lists independent uniform circle coordinates
\begin{equation}
 \mathbf s=(s_0,\ldots,s_r),\qquad
 \mathbf t=(t_0,\ldots,t_r).
 \label{ang:lists}
\end{equation}
In the four-leaf example, the coordinates attached to the vertices and
carriers are as follows:
\[
\begin{array}{c|ccccc}
 v&o&k_0&k_1&k_2&k_3\\ \hline
 s_v&s_1&s_2&s_4&s_6&s_8\\
 t_v&t_1&t_8&t_6&t_4&t_2
\end{array}
\qquad
\begin{array}{c|cccc}
 k&k_0&k_1&k_2&k_3\\ \hline
 s'_k&s_3&s_5&s_7&s_9\\
 t'_k&t_9&t_7&t_5&t_3
\end{array}
\]
Thus the subscript on $s_j$ or $t_j$ is a \emph{position in its own
list}, whereas the subscript $v$ in $s_v,t_v$ names the common vertex.
For instance, $s_{k_1}=s_4$ but $t_{k_1}=t_6$, because $k_1$ occurs at
position $4$ in the first enlarged list and at position $6$ in the
second.

We use $s_v,t_v$ for the entries at the vertex $v$ and $s'_k,t'_k$ for
the entries at the carriers of $k$. Thus in our example $s_{k_0}=s_2$
and $t_{k_0}=t_8$. We use $o$ for the root throughout the angular
argument, since $r$ now denotes the final position in each list.

Let $g\colon\mathbb T\to[0,1]$ be Riemann integrable. We shall choose it
later. At a vertex and along a path use the tests
\begin{equation}
 W_v^\circ=\mathbf 1_{[0,p)}(s_v-t_v\bmod 1),\qquad
 m_k^\circ=\prod_{v\in[k]}W_v^\circ .
 \label{ang:angulartests}
\end{equation}
Since $s_v,t_v\in[0,1)$, the expression in the indicator means
\[
 s_v-t_v\bmod 1=
 \begin{cases}
   s_v-t_v, & s_v\ge t_v,\\
   1+s_v-t_v, & s_v<t_v.
 \end{cases}
\]
For example, in the four-leaf case $q=4$, so $p=1/4$, and
\[
\begin{array}{c|c|c}
 (s_v,t_v)&s_v-t_v\bmod 1&W_v^\circ\\ \hline
 (7/8,\,3/4)&1/8&1\\
 (1/8,\,15/16)&3/16&1\\
 (1/8,\,5/8)&1/2&0\\
 (1/2,\,1/4)&1/4&0
\end{array}
\]
The second line illustrates the wrap around at $0$: the ordinary
difference is $-13/16$, but its representative in $[0,1)$ is $3/16$.
The last line also records that the interval $[0,p)$ is half open, so the
endpoint $p$ itself is not counted as a success.

The circle symbol is
\begin{equation}
 B_a^\circ(\mathbf s,\mathbf t)
 =g(s_0)g(t_0)\sum_{k\in\mathcal L}a_k m_k^\circ
     \sin\bigl(2\pi(s'_k+t'_k)\bigr).
 \label{ang:angular}
\end{equation}

With $t_v$ fixed, the successful $s_v$ form a translated arc of length $p$.
With $s_v$ fixed, the successful $t_v$ form a reflected and translated arc
of the same length. Consequently the probability of success is $p$ even
when either variable is prescribed.

There is a useful distinction between the difference in \eqref{ang:angulartests}
and the sum in \eqref{ang:angular}. A Fourier mode of the strip has the form
\begin{equation}
 e\bigl(m(s_v-t_v)\bigr)=e(ms_v)e(-mt_v),\qquad m\in\mathbb Z .
 \label{ang:mixedmodes}
\end{equation}
When $m\ne0$ the two frequencies have opposite signs. On the other hand,
\begin{equation}
 \sin\bigl(2\pi(s'_k+t'_k)\bigr)
 =\frac{e(s'_k)e(t'_k)-e(-s'_k)e(-t'_k)}{2i}.
 \label{ang:equalmodes}
\end{equation}
Within each product on the right the signs agree.
In Section~\ref{aemb:start} the opposite signs in \eqref{ang:mixedmodes}
will cancel a cross term at each vertex. In Section~\ref{car:start}
the matching signs in \eqref{ang:equalmodes} will tell us which
commutator blocks can survive.

\subsection{Which sign does the angular operator use?}

For $\alpha=(\alpha_0,\ldots,\alpha_r)\in\mathbb Z^{r+1}$ the character
with frequency $\alpha$ on the first list is the function
\begin{equation}
 e(\alpha\cdot\mathbf s)
   =e\left(\sum_{\ell=0}^r\alpha_\ell s_\ell\right)
   =\prod_{\ell=0}^r e(\alpha_\ell s_\ell).
 \label{ang:listchar}
\end{equation}
A trigonometric polynomial is a finite linear combination of characters.
On two lists the characters are products of one character on each list.

Read a frequency vector from the right until a nonzero entry is found.
Define
\begin{equation}
 \sigma(\alpha)=
 \begin{cases}
  \operatorname{sgn}(\alpha_\ell),
     &\ell=\max\{j:\alpha_j\ne0\},\quad\alpha\ne0,\\
  +1,&\alpha=0 .
 \end{cases}
 \label{ang:sig}
\end{equation}
For instance, $\sigma(7,-2,0)=-1$, even though $7$ has larger absolute
value than $-2$. The position of the entry decides which sign we use.

Define the angular operator on a single list by
\begin{equation}
 \mathcal H e(\alpha\cdot\mathbf s)
    =-i\sigma(\alpha)e(\alpha\cdot\mathbf s).
 \label{ang:mult}
\end{equation}
The characters form an orthonormal basis, so multiplication of their
coefficients by numbers of modulus one preserves the $L^2$ norm. Conjugating
the multiplier gives its negative, and squaring it gives $-1$ even at
frequency zero. Thus
\begin{equation}
 \|\mathcal H f\|_2=\|f\|_2,\qquad
 \mathcal H^*=-\mathcal H,\qquad
 \mathcal H^2=-\mathrm{Id}.
 \label{ang:Hprops}
\end{equation}
The zero frequency matters here. For example, $\mathcal H(\mathbf 1)=-i\mathbf 1$.
The operators $\mathcal H_1$ and $\mathcal H_2$ on the two lists act on
$\mathbf s$ and $\mathbf t$, respectively, and they commute.

We keep the complex inner product $\langle f,h\rangle=\int f\overline h$,
linear in the first variable and conjugate linear in the second. This is
what a \emph{sesquilinear} pairing means here. In particular, we will
keep the conjugation on the output test. The sign convention at zero
prevents us from freely interchanging opposite frequency signs by
conjugation on the circle. The block identity \eqref{sib:block} still follows
from the eigenvalues alone. The further step of replacing the second test
by a conjugate with reversed signs requires care here.

\begin{proposition}[Angular estimate, strengthening Proposition~5.2 of \cite{DYAD}]
\label{ang:angularprop}
For every $g$ as above and all real leaf weights,
\begin{equation}
 \|C^{\mathcal H}_{B_a^\circ}\|_{L^2(\mathbb T^{2(r+1)})\to
                                     L^2(\mathbb T^{2(r+1)})}\le 4(1+\sqrt7)A\le 15A .
 \label{ang:bound}
\end{equation}
\end{proposition}

The bound in Proposition~5.2 of \cite{DYAD} is $20A$. We prove the
stronger bound \eqref{ang:bound} directly on the product of circles.
First we control the sum over all surviving paths for an input with
equal frequency signs. Then we prove that precisely these signs occur
in the terms for which we need that estimate.

\section{The projected embedding for angular strips}
\label{aemb:start}

The purpose of this section is exactly the purpose of Proposition~11.1
in the dyadic companion \cite{DYAD}: first prove a projected estimate
for one strip in the presence of arbitrary earlier information, and then
sum it uniformly over the whole reverse-ordered tree.  The continuous
local statement is stronger: it is an identity rather than an inequality.

\begin{center}
\small
\setlength{\tabcolsep}{5pt}
\renewcommand{\arraystretch}{1.25}
\begin{tabular}{@{}L{0.27\textwidth}L{0.31\textwidth}L{0.31\textwidth}@{}}
\toprule
 & \textbf{Dyadic Proposition 11.1} & \textbf{Continuous Proposition \ref{aemb:prop}}\\
\midrule
local strip
 & $\|P^S(W_vh)\|_2\le\sqrt2\,p\|h\|_2$
 & $P(W_v^\circ h)=pPh$ exactly\\
projection
 & $P^S_{++}$ or $P^S_{--}$
 & $Q_{++}$ or $Q_{--}$\\
whole tree
 & $\sum_k\|m_kL_kP^Sf\|_2^2\le K_S\|f\|_2^2$, $K_S<8$
 & $\sum_k\|m_k^\circ L_kPf\|_2^2\le K_\circ\|f\|_2^2$, $K_\circ<7$\\
source of cancellation
 & sibling pairs in the Haar expansion
 & nonconstant strip modes $(m,-m)$\\
\bottomrule
\end{tabular}
\end{center}

\subsection{Prefix projections and the two equal-sign spaces}

Recall the enlarged horizontal and vertical lists in \eqref{ang:lists}.
All integrals in this section and the next use product probability measure
on the circles.  For a vertex $v$, the prefix before $v$ in a list consists
of all positions strictly preceding $v$; the prefix through $v$ includes
$v$ itself.  Positions from other branches may occur in either prefix.

Let $D_v^x$ retain the horizontal prefix before $v$ and average over all
remaining horizontal variables.  Let $L_v^x$ retain the prefix through
$v$.  Define $D_v^y,L_v^y$ by interchanging the lists, and put
\begin{equation}
 D_v=D_v^xD_v^y,
 \qquad
 L_v=L_v^xL_v^y.
 \label{aemb:prefix}
\end{equation}
For example, in \eqref{ang:listex1}--\eqref{ang:listex2}, $D_{k_0}$
keeps $s_0,s_1$ and $t_0,\ldots,t_7$, while $L_{k_0}$ also keeps
$s_2,t_8$.  Neither keeps the carrier of $k_0$.

Averaging a character over a circle annihilates it unless the frequency
in that position is zero.  Hence the prefix maps are commuting orthogonal
projections.  For $\varepsilon,\eta\in\{-1,1\}$ let
$Q_{\varepsilon\eta}$ retain the characters whose last-nonzero signs in
the two lists are $\varepsilon,\eta$.  Since the angular multiplier is
$-i\sigma$, frequency signs and eigenvalue signs are related by
\begin{equation}
 Q_{\varepsilon\eta}=P^{\mathcal H}_{-\varepsilon,-\eta},
 \qquad
 Q_{++}=P^{\mathcal H}_{--},
 \qquad
 Q_{--}=P^{\mathcal H}_{++}.
 \label{aemb:signs}
\end{equation}
Fix throughout this section one of the two equal-sign projections
\begin{equation}
 P=Q_{++}\quad\text{or}\quad P=Q_{--}.
 \label{aemb:P}
\end{equation}
It acts diagonally on characters and therefore commutes with every prefix
projection.

Extend $[k]$ to all vertices: $[v]$ is the path from the root $o$ to $v$.
Put
\begin{equation}
 m_v^\circ=\prod_{w\in[v]}W_w^\circ,
 \qquad
 m_{<v}^\circ=\prod_{w\in[v]\setminus\{v\}}W_w^\circ,
 \qquad
 m_v^\circ=m_{<v}^\circ W_v^\circ.
 \label{aemb:products}
\end{equation}
At the root the empty product is one.  At a leaf this is the path factor
from \eqref{ang:angulartests}.

\begin{proposition}[Projected embedding for angular strips]
\label{aemb:prop}
Let $P$ be either projection in \eqref{aemb:P}.

\emph{Local statement.}  For every vertex $v$ and every $h$ with
$D_vh=h$,
\begin{equation}
 P(W_v^\circ h)=pPh,
 \qquad
 P\bigl((W_v^\circ-p)h\bigr)=0.
 \label{aemb:exact}
\end{equation}
In particular,
\begin{equation}
 \|W_v^\circ h\|_2^2=p\|h\|_2^2,
 \qquad
 \|P(W_v^\circ h)\|_2=p\|Ph\|_2\le p\|h\|_2.
 \label{aemb:gain}
\end{equation}

\emph{Whole-tree statement.}  For every $f$,
\begin{equation}
 \sum_{k\in\mathcal L}\|m_k^\circ L_kPf\|_2^2
 \le K_\circ\|f\|_2^2,
 \qquad
 K_\circ=p+3+2B<7,
 \label{aemb:embedding}
\end{equation}
where
\begin{equation}
 B=
 \begin{cases}
 1,&n=2,\\
 (1-\sqrt p)^{-2},&n\ge3.
 \end{cases}
 \label{aemb:B}
\end{equation}
\end{proposition}

The statement has deliberately been written in the same two-part form as
\cite[Proposition~11.1]{DYAD}.  The factor before projection is
$\sqrt p$; after projection it is exactly $p$.  Thus the same additional
$\sqrt p$ gain appears, with constant one instead of $\sqrt2$.

\subsection{Proof of the local projected identity}

Let $D_vh=h$.  Then $h$ depends only on the two prefixes before $v$.
Expand $\mathbf 1_{[0,p)}$ on the circle and substitute $s_v-t_v$:
\begin{equation}
 W_v^\circ h
 =ph+\sum_{m\ne0}c_m e(ms_v)e(-mt_v)h,
 \qquad
 c_m=\int_0^p e(-mt)\,dt.
 \label{aemb:series}
\end{equation}
This identity holds in $L^2$.  Indeed, $s_v-t_v$ is uniform and
independent of both prefixes; an $L^2$ Fourier approximation error
$\delta$ becomes exactly $\delta\|h\|_2$ after multiplication by $h$.

For $m\ne0$, multiplication inserts the two frequencies $m$ and $-m$
into positions that were zero in every character of $h$.  Every later
position remains zero.  Hence the two last nonzero entries have opposite
signs, regardless of the earlier frequencies.  Both equal-sign
projections annihilate the term.  Passing to the $L^2$ limit proves
\eqref{aemb:exact}.  Since $(W_v^\circ)^2=W_v^\circ$, integration in the
two new variables gives the first equality in \eqref{aemb:gain}; the
second follows from \eqref{aemb:exact}.

This is the exact periodic version of the almost-eigenfunction phenomenon
in \eqref{intro:strip}: the nonconstant strip frequencies lie on the line
$(m,-m)$, and only the constant coefficient can survive an equal-sign
projection.

\subsection{The energy identity at one vertex}

It suffices to prove \eqref{aemb:embedding} for a function $f$ satisfying
$Pf=f$; apply the result to $Pf$ and use $\|Pf\|_2\le\|f\|_2$.
For such an $f$ define
\begin{equation}
 E_v=\|m_v^\circ L_vf\|_2^2,
 \qquad
 d_v=(L_v-D_v)f.
 \label{aemb:energy}
\end{equation}
The function $d_v$ is the information first revealed at the two positions
of $v$.  Since $D_vL_v=D_v$, one has $D_vd_v=0$.  Also $Pd_v=d_v$.

Write $L_vf=D_vf+d_v$ and inspect the cross term after multiplication by
$m_v^\circ$.  Since $m_v^\circ$ is an indicator,
\begin{align}
 \langle m_v^\circ D_vf,m_v^\circ d_v\rangle
 &=\langle W_v^\circ m_{<v}^\circ D_vf,d_v\rangle
       \label{aemb:cross1}\\
 &=\langle P(W_v^\circ m_{<v}^\circ D_vf),d_v\rangle
       \label{aemb:cross2}\\
 &=p\langle P(m_{<v}^\circ D_vf),d_v\rangle=0.
       \label{aemb:cross3}
\end{align}
Every proper ancestor of $v$ precedes $v$ in both lists, so
$h=m_{<v}^\circ D_vf$ satisfies $D_vh=h$ and the local identity applies.
The final inner product vanishes because $D_vP h=P h$ while $D_vd_v=0$.
Averaging the first square in the variables $s_v,t_v$ now gives
\begin{equation}
 E_v=p\|m_{<v}^\circ D_vf\|_2^2+\|m_v^\circ d_v\|_2^2.
 \label{aemb:rec}
\end{equation}
This is the continuous counterpart of the one-strip energy decomposition
inside the proof of dyadic Proposition~11.1.

\subsection{Telescoping over the tree}

Write $u\to v$ when $v$ is a child of $u$.  Then
$m_{<v}^\circ=m_u^\circ$.  Both prefixes through $u$ lie inside the
prefixes before $v$, so $L_uD_v=L_u$.  Since $m_u^\circ$ depends only on
variables retained by $L_u$, multiplication by it commutes with $L_u$.
The two summands below are therefore orthogonal:
\begin{equation}
 \|m_{<v}^\circ D_vf\|_2^2
 =E_u+\|m_u^\circ(D_v-L_u)f\|_2^2.
 \label{aemb:parent}
\end{equation}
Sum \eqref{aemb:rec} over all vertices and use \eqref{aemb:parent} for
nonroot vertices.  Every nonterminal $u$ has $q$ children, so the $q$
occurrences of $pE_u$ add to $qpE_u=E_u$ and cancel the copy on the left.
Thus
\begin{equation}
 \sum_{k\in\mathcal L}E_k
 =p\|D_of\|_2^2
 +\sum_{v\in\mathcal V}\|m_v^\circ d_v\|_2^2
 +p\sum_{u\to v}\|m_u^\circ(D_v-L_u)f\|_2^2.
 \label{aemb:telescope}
\end{equation}
The first term is at most $p\|f\|_2^2$.  A character in $d_v$ has no
nonzero entry after $v$ in either list and has at least one nonzero entry
at $v$.  Thus $v$ is the last nonzero position in at least one list.
A character has at most two such vertices.  Parseval gives
\begin{equation}
 \sum_{v\in\mathcal V}\|m_v^\circ d_v\|_2^2
 \le\sum_v\|d_v\|_2^2\le2\|f\|_2^2.
 \label{aemb:twice}
\end{equation}

\subsection{Two intervening positions}

For an edge $u\to v$ put
\begin{equation}
 X=D_v^x-L_u^x,
 \qquad
 Y=D_v^y-L_u^y.
 \label{aemb:gaps}
\end{equation}
Then
\begin{equation}
 D_v-L_u=XY+XL_u^y+L_u^xY.
 \label{aemb:split}
\end{equation}
The three projections select disjoint character sets and commute with
multiplication by $m_u^\circ$, so they remain orthogonal after that
multiplication.

Suppose $v$ is child $j$ of $u$.  Between $u$ and $v$ the horizontal list
contains positions in subtrees with child label less than $j$, whereas
the reverse vertical list contains positions in subtrees with label greater
than $j$.  Hence a character selected by $XY$ has its last horizontal and
vertical positions in two distinct child subtrees of $u$.  Their last
common ancestor is exactly $u$.  For a fixed character there is at most
one such parent and at most $q$ possible children.  Dropping the indicator
and applying Parseval,
\begin{equation}
 p\sum_{u\to v}\|m_u^\circ XYf\|_2^2
 \le p\sum_{u\to v}\|XYf\|_2^2
 \le pq\|f\|_2^2=\|f\|_2^2.
 \label{aemb:both}
\end{equation}

\subsection{One intervening position and the ancestor chain}

Consider $XL_u^y$.  Let $\Delta_a^x$ project onto characters whose last
nonzero horizontal position is $a$.  For a fixed position $a$, the
possible $u$ form a chain $\mathcal A(a)$ of proper ancestors of the
vertex at $a$ (or of the leaf whose carrier is at $a$).  There are at most
$q$ choices of $v$ for each $u$, and the term with fixed $a,u$ is
independent of that choice.  Since $pq=1$,
\begin{equation}
 p\sum_{u\to v}\|m_u^\circ XL_u^yf\|_2^2
 \le\sum_a\sum_{u\in\mathcal A(a)}
       \|m_u^\circ L_u^y\Delta_a^xf\|_2^2.
 \label{aemb:chain}
\end{equation}

List a nonempty chain as $u_1=o,u_2,\ldots,u_b$, put
$z=\Delta_a^xf$, and set
\begin{equation}
 z_1=L_{u_1}^yz,
 \qquad
 z_j=(L_{u_j}^y-L_{u_{j-1}}^y)z\ (2\le j\le b),
 \qquad
 \lambda_j=\|m_{u_j}^\circ L_{u_j}^yz\|_2.
 \label{aemb:increments}
\end{equation}
The $z_j$ are orthogonal and
$\sum_j\|z_j\|_2^2\le\|z\|_2^2$.  Moreover,
\begin{equation}
 m_{u_j}^\circ L_{u_j}^yz
 =W_{u_j}^\circ m_{u_{j-1}}^\circ L_{u_{j-1}}^yz
  +m_{u_j}^\circ z_j.
 \label{aemb:chain-split}
\end{equation}
The old term can depend on every horizontal coordinate, including
$s_{u_j}$, but is independent of $t_{u_j}$.  For each fixed $s_{u_j}$
the successful $t_{u_j}$ form an arc of length $p$.  Integrating in
$t_{u_j}$ first gives
\begin{equation}
 \lambda_j\le\sqrt p\,\lambda_{j-1}+\|z_j\|_2,
 \qquad \lambda_0=0.
 \label{aemb:recurrence}
\end{equation}
Taking the Euclidean norm in $j$,
\begin{equation}
 \left(\sum_{j=1}^b\lambda_j^2\right)^{1/2}
 \le\sqrt p\left(\sum_{j=1}^b\lambda_j^2\right)^{1/2}+\|z\|_2.
 \label{aemb:triangle}
\end{equation}
For $n\ge3$ this yields the constant $(1-\sqrt p)^{-2}$; for $n=2$
the chain has length at most one and the constant is one.  Therefore
\begin{equation}
 \sum_{j=1}^b\lambda_j^2\le B\|z\|_2^2
 \label{aemb:chain-bound}
\end{equation}
with $B$ as in \eqref{aemb:B}.  Summing in $a$ gives a contribution at
most $B\|f\|_2^2$.  The term $L_u^xY$ is symmetric and gives the same
bound.

\subsection{Completion of the whole-tree estimate}

Insert \eqref{aemb:twice}, \eqref{aemb:both}, and the two chain bounds
into \eqref{aemb:telescope}:
\begin{equation}
 \sum_{k\in\mathcal L}E_k
 \le(p+2+1+B+B)\|f\|_2^2=K_\circ\|f\|_2^2.
 \label{aemb:done}
\end{equation}
For $n=2$, $K_\circ\le1/4+5<7$.  For $n\ge3$, the power of two
$q\ge n^2$ is at least $16$, so $p\le1/16$ and $B\le16/9$.  Hence
$p+3+2B<7$.  This proves Proposition~\ref{aemb:prop}.
\hfill$\square$

\section{The continuous analogue of the dyadic commutator lemma}
\label{car:start}

This section is organized to match Lemma~12.1 of \cite{DYAD}.  The
carrier replaces the final Haar band.  It forces both commutator signs to
reverse in the same direction; after that, the four choices ``low or
carrier in each coordinate'' replace the dyadic $L_k$, $J_k$, and $N_k$
decomposition.

\subsection{The opposite-sign block formula}

Let the input character have frequency signs
$(\varepsilon_1,\varepsilon_2)$ and the output character signs
$(\eta_1,\eta_2)$.  By \eqref{sib:scalar}, the two commutations contribute
\begin{equation}
 [-i(\varepsilon_1-\eta_1)]
 [-i(\varepsilon_2-\eta_2)]
 =\begin{cases}
  -4\eta_1\eta_2,&
   (\varepsilon_1,\varepsilon_2)=(-\eta_1,-\eta_2),\\
  0,&\text{otherwise}.
 \end{cases}
 \label{car:scalar}
\end{equation}
Thus both signs must reverse.  Since the four input spaces and their
corresponding output spaces are orthogonal,
\begin{equation}
 \|C_{B_a^\circ}^{\mathcal H}\|
 =4\max_{\varepsilon,\eta\in\{-1,1\}}
   \|Q_{\varepsilon\eta}M_{B_a^\circ}Q_{-\varepsilon,-\eta}\|.
 \label{car:block}
\end{equation}
We keep the conjugate on the output test in the inner product.  This
avoids any unnecessary assertion about conjugation of an entirely zero
frequency list.

\subsection{The carrier forces equal signs}

For a leaf $k$ and $\delta\in\{-1,1\}$ write
\begin{equation}
 U_{k,\delta}
 =\frac{\delta}{2i}\,g(s_0)g(t_0)m_k^\circ
   e(\delta s'_k)e(\delta t'_k),
 \qquad
 B_a^\circ=\sum_{k\in\mathcal L}a_k(U_{k,1}+U_{k,-1}).
 \label{car:summand}
\end{equation}
Every factor before the two carrier exponentials uses positions strictly
before the carrier.  Hence in a nonzero matrix entry of
$M_{U_{k,\delta}}$, input and output agree after the carrier, and at the
carrier the output frequency is the input frequency plus $\delta$.

If a later entry were nonzero, input and output would have the same last
nonzero entry and could not change sign.  Thus all later entries vanish.
If $c$ is the input carrier frequency, a sign reversal is possible only
when
\begin{equation}
 (c,c+\delta)=(0,\delta)
 \quad\text{or}\quad
 (c,c+\delta)=(-\delta,0).
 \label{car:two}
\end{equation}
Indeed, two nonzero integers differing by one have the same sign.  In
both cases the list sign changes from $-\delta$ to $\delta$.  Since the
same $\delta$ occurs in the two lists, the only pair changes are
\begin{equation}
 (-- )\longrightarrow(++)\quad(\delta=1),
 \qquad
 (++)\longrightarrow(-- )\quad(\delta=-1).
 \label{car:directions}
\end{equation}
The mixed-sign blocks in \eqref{car:block} vanish, and in either surviving
block only one exponential from the sine contributes.

\subsection{Low and carrier projections at a leaf}

Let $V_k^x$ select characters whose last nonzero horizontal position is
the carrier of $k$, and define $V_k^y$ similarly.  Since the carrier
immediately follows the leaf, $L_k^x$ selects characters with zero entries
at and after the horizontal carrier; similarly for $L_k^y$.  Put
\begin{equation}
 L_k=L_k^xL_k^y,
 \qquad
 N_k=V_k^xV_k^y,
 \qquad
 R_k=V_k^xL_k^y,
 \qquad
 T_k=L_k^xV_k^y.
 \label{car:four}
\end{equation}
The four symbols mean, respectively: low--low, carrier--carrier,
carrier--low, and low--carrier.

\begin{lemma}[A bound using the continuous projected embedding]
\label{car:lemma}
Let $K_\circ$ be the embedding constant in Proposition~\ref{aemb:prop}.
For the angular symbol \eqref{ang:angular},
\begin{equation}
 \|C_{B_a^\circ}^{\mathcal H}\|
 \le4(1+\sqrt{K_\circ})A
 \le4(1+\sqrt7)A.
 \label{car:lemma-bound}
\end{equation}
\end{lemma}

\begin{proof}
Fix $\delta$, and choose unit vectors $f,h$ with
$Q_{-\delta,-\delta}f=f$ and $Q_{\delta,\delta}h=h$.

\textbf{Step 1: the exact four-term decomposition.}
Condition \eqref{car:two} says that in each coordinate one side has zero
carrier frequency and the other has nonzero carrier frequency.  The four
choices give
\begin{equation}
\begin{aligned}
 \langle U_{k,\delta}f,h\rangle
 &=\langle U_{k,\delta}L_kf,N_kh\rangle
  +\langle U_{k,\delta}N_kf,L_kh\rangle\\
 &\quad+\langle U_{k,\delta}R_kf,T_kh\rangle
  +\langle U_{k,\delta}T_kf,R_kh\rangle.
\end{aligned}
\label{car:terms}
\end{equation}
For finite Fourier sums this follows by integrating in the carrier and
all later coordinates.  General $L^2$ functions follow by truncation,
since $|U_{k,\delta}|\le m_k^\circ/2\le1/2$.

\textbf{Step 2: orthogonality of the carrier pieces.}
Distinct leaves have distinct carrier positions in each list.  Hence,
for every $z$,
\begin{equation}
 \sum_k\|N_kz\|_2^2\le\|z\|_2^2,
 \qquad
 \sum_k\|R_kz\|_2^2\le\|z\|_2^2,
 \qquad
 \sum_k\|T_kz\|_2^2\le\|z\|_2^2.
 \label{car:orth}
\end{equation}
The low projections $L_k$ can overlap; they are precisely the pieces for
which Proposition~\ref{aemb:prop} is required.

\textbf{Step 3: which of the two projections is used?}
This is the direct continuous counterpart of Step~4 in the proof of
\cite[Lemma~12.1]{DYAD}.  The table records the sign space of the low
factor and therefore the projection to be used in
\eqref{aemb:embedding}.

\begin{center}
\small
\setlength{\tabcolsep}{5pt}
\renewcommand{\arraystretch}{1.25}
\begin{tabular}{@{}c c c c@{}}
\toprule
$\delta$ & surviving block & low factor & projection in Proposition~\ref{aemb:prop}\\
\midrule
$+1$ & $Q_{++}M_{U_{k,1}}Q_{--}$ & $L_kf$ & $Q_{--}$\\
$+1$ & $Q_{++}M_{U_{k,1}}Q_{--}$ & $L_kh$ & $Q_{++}$\\
$-1$ & $Q_{--}M_{U_{k,-1}}Q_{++}$ & $L_kf$ & $Q_{++}$\\
$-1$ & $Q_{--}M_{U_{k,-1}}Q_{++}$ & $L_kh$ & $Q_{--}$\\
\bottomrule
\end{tabular}
\end{center}

For example, when $\delta=1$, the input is in $Q_{--}$ and the output
is in $Q_{++}$.  The first term of \eqref{car:terms} has the low factor
on the input, so we use $P=Q_{--}$.  The second has the low factor on the
output, so we use $P=Q_{++}$.  When $\delta=-1$ the two projections
exchange places.  Thus, exactly as in the dyadic proof, only the two
equal-sign embeddings are ever required.

\textbf{Step 4: estimate the four terms.}
Since $|a_kU_{k,\delta}|\le Am_k^\circ/2$, Cauchy--Schwarz,
Proposition~\ref{aemb:prop}, and \eqref{car:orth} give
\begin{align}
 \left|\sum_k a_k\langle U_{k,\delta}L_kf,N_kh\rangle\right|
 &\le\frac A2
 \left(\sum_k\|m_k^\circ L_kf\|_2^2\right)^{1/2}
 \left(\sum_k\|N_kh\|_2^2\right)^{1/2}
 \le\frac A2\sqrt{K_\circ},
 \label{car:first-bound}\\
 \left|\sum_k a_k\langle U_{k,\delta}N_kf,L_kh\rangle\right|
 &\le\frac A2\sqrt{K_\circ}.
 \label{car:second}
\end{align}
Both remaining terms have a carrier on each side.  Therefore
\begin{equation}
 \left|\sum_k a_k\langle U_{k,\delta}R_kf,T_kh\rangle\right|
 \le\frac A2,
 \qquad
 \left|\sum_k a_k\langle U_{k,\delta}T_kf,R_kh\rangle\right|
 \le\frac A2.
 \label{car:cross}
\end{equation}
The norm of either surviving multiplication block is at most
$A(1+\sqrt{K_\circ})$.  Formula \eqref{car:block} supplies the factor four,
which proves \eqref{car:lemma-bound}.
\end{proof}

Since $K_\circ<7$, Lemma~\ref{car:lemma} yields
\begin{equation}
 \|C_{B_a^\circ}^{\mathcal H}\|
 \le4(1+\sqrt7)A\le15A.
 \label{car:bound}
\end{equation}
This proves Proposition~\ref{ang:angularprop}.  The bound is uniform in
the input functions, the tree, and the choice $0\le g\le1$.  The strip
used a \emph{difference} of angles to obtain the projected identity; the
carrier used a \emph{sum} of angles to force the two equal-sign blocks.

\section{From the two angular lists to the plane}
\label{tr:start}

The cancellation in \eqref{aemb:exact} used a new pair of independent
coordinates at each vertex. In ordinary planar frequency coordinates,
adding $(0,2m)$ to a strip frequency $(m,-m)$ gives $(m,m)$, so even
the signs can change. We must explain how to recover the bound
\eqref{car:bound} when there is just one horizontal variable $x$ and
one vertical variable $y$.

We will insert several different multiples of $x$ in the horizontal list,
and do the same with $y$ in the vertical list. The idea of using widely
separated oscillations occurs in \cite[\S\S 5 and 7]{KT}. The role of the
last nonzero frequency also appears in \cite[\S 6]{DP}.
Here we need an estimate for the \emph{operator norm}. In particular,
someone choosing the two test functions on the plane may first look at
all the multiples we chose. The upper bound has to hold for every such
choice of test functions.

\subsection{What happens to a single angular frequency?}

Write $\alpha=(\alpha_1,\alpha_2)$, where $\alpha_1$ and $\alpha_2$
are integer vectors with positions $0,\ldots,r$. Position $0$ is the
initial position of the corresponding list. With the two lists of
angles $\mathbf s,\mathbf t$ in \eqref{ang:lists}, the character at
$\alpha$ is the function
\begin{equation}
 E_\alpha(\mathbf s,\mathbf t)=e(\alpha_1\cdot\mathbf s+\alpha_2\cdot\mathbf t),
 \qquad
 \alpha_1\cdot\mathbf s=\sum_{j=0}^r\alpha_{1,j}s_j.
 \label{tr:characters}
\end{equation}
A trigonometric polynomial is a finite linear combination of such functions.
We write it as
\begin{equation}
 P=\sum_{\nu\in\Gamma}\widehat P(\nu)E_\nu,
 \qquad
 \widehat P(\nu)=\int_{\mathbb T^{2(r+1)}}P\,\overline{E_\nu}.
 \label{tr:polynomial}
\end{equation}
Here $\Gamma$ is a finite set containing the support of the coefficients,
and the torus has total measure one.

Choose positive numbers $d_j^x,d_j^y$ at the positions of the two lists.
The letter $d$ in this section denotes the collection of these numbers.
Define the substitution
\begin{equation}
 R_dP(x,y)
 =P\big((d_j^x x)_{j=0}^r,(d_j^y y)_{j=0}^r\big),
 \label{tr:substitution}
\end{equation}
where each entry is read modulo one. To avoid using a position number
as a coordinate number, we use $d^1=d^x$ and $d^2=d^y$ for the two
linear forms
\begin{equation}
 d^x(\alpha_1)=\sum_{j=0}^r d_j^x\alpha_{1,j},
 \qquad
 d^y(\alpha_2)=\sum_{j=0}^r d_j^y\alpha_{2,j}.
 \label{tr:forms}
\end{equation}
Substitution turns the whole index $\alpha$ into one point in planar
frequency space. Indeed,
\begin{equation}
 d(\alpha)=\big(d^x(\alpha_1),d^y(\alpha_2)\big),
 \qquad
 R_dE_\alpha(x,y)=e\big(d(\alpha)\cdot(x,y)\big).
 \label{tr:points}
\end{equation}
In particular $d(\alpha+\nu)=d(\alpha)+d(\nu)$. This identity will
tell us exactly which frequencies can interact after multiplication by
the symbol.

We take a sequence of choices of $d$ for which
\begin{equation}
 R=\min_{\substack{a\in\{x,y\}\\0\le j<r}}
 \frac{d_{j+1}^a}{d_j^a}\longrightarrow\infty.
 \label{tr:ratios}
\end{equation}
The number $R$ here measures the separation between successive positions.
The two lists may have different weights.

\begin{lemma}[Periodization in operator norm]\label{tr:period}
Use the angular sign $\sigma(0)=+1$ on each list. For every fixed
trigonometric polynomial $P$,
\begin{equation}
 \lim_{R\to\infty}
 \|C^H_{R_dP}\|_{L^2(\mathbb R^2)\to L^2(\mathbb R^2)}
 =
 \|C^{\mathcal H}_P\|_{L^2(\mathbb T^{2(r+1)})\to L^2(\mathbb T^{2(r+1)})}.
 \label{tr:limit}
\end{equation}
For the upper bound, let $\Gamma$ be fixed and suppose that
$|\widehat P(\nu)|\le B_0$ for $\nu\in\Gamma$. Given $\epsilon>0$,
one lower bound on $R$, depending only on $\Gamma,B_0,r,\epsilon$,
suffices to ensure
\begin{equation}
 \|C^H_{R_dP}\|\le \|C^{\mathcal H}_P\|+\epsilon
 \label{tr:uniform}
\end{equation}
for all these polynomials simultaneously.
\end{lemma}

We prove the lemma in steps. The angular computation takes place on
integer indices. The planar computation takes place on points of
$\mathbb R^2$.

\subsection{The matrix of the angular commutator}

We now write the sign computation from \eqref{car:scalar} as a matrix
formula for a general trigonometric polynomial $P$. In this section
$P$ denotes the symbol. The column index $\alpha$ specifies the input
and the row index $\beta$ the output. The functions $E_\alpha$
form an orthonormal basis. In this basis multiplication by $P$ has entries
\begin{equation}
 \langle P E_\alpha,E_\beta\rangle
 = \int P E_{\alpha-\beta}
 = \widehat P(\beta-\alpha).
 \label{tr:multiply}
\end{equation}
A Fourier multiplier $T$ acts diagonally, meaning that
$T E_\alpha=t(\alpha)E_\alpha$ for a scalar $t(\alpha)$. If an operator
$A_0$ has entries $A_0(\beta,\alpha)$, the two terms of $[A_0,T]$ have
entries
\begin{equation}
 (A_0T)(\beta,\alpha)=A_0(\beta,\alpha)t(\alpha),
 \qquad
 (TA_0)(\beta,\alpha)=t(\beta)A_0(\beta,\alpha).
 \label{tr:diagonal}
\end{equation}
Thus each commutation multiplies the original entry by the input
multiplier minus the output multiplier. For $i=1,2$ put
$t_i^\circ(\alpha)=-\mathrm i\,\sigma(\alpha_i)$, where $\mathrm i$
is the imaginary unit. Applying this rule twice gives
\begin{equation}
 \langle C_P^{\mathcal H}E_\alpha,E_\beta\rangle
 =\widehat P(\beta-\alpha)
 \prod_{i=1}^2\big(t_i^\circ(\alpha)-t_i^\circ(\beta)\big).
 \label{tr:matrix}
\end{equation}
This formula retains the convention at zero even if an entire input or
output list is zero.

\subsection{One finite box and the order of its indices}

Fix a positive integer $J$. Write
\begin{equation}
 \Lambda_0=\{-J,-J+1,\ldots,J\}^{r+1},
 \qquad \Lambda=\Lambda_0\times\Lambda_0.
 \label{tr:box}
\end{equation}
On a single list, compare different vectors $a,b$ by finding the
\emph{last} position $m$ where they differ. We say $a$ comes before $b$
when $a_m<b_m$. The following observation is the reason for choosing
the weights in \eqref{tr:ratios}.

For example, consider the horizontal list. The last differing term in
$d^x(b)-d^x(a)$ has magnitude at least $d_m^x$, since $b_m-a_m$ is a
nonzero integer. For $R>1$ the preceding terms have total magnitude at
most
\begin{equation}
 \left|\sum_{j<m}d_j^x(b_j-a_j)\right|
 \le 2J\sum_{j<m}d_j^x
 \le 2Jd_m^x\sum_{l=1}^\infty R^{-l}
 =\frac{2J}{R-1}d_m^x.
 \label{tr:dominance}
\end{equation}
For $R>2J+1$ this is strictly smaller than $d_m^x$. Thus the increasing
order of the real numbers $d^x(a)$ is precisely the order we just
defined. The same calculation works for $d^y$. In particular two
distinct indices in $\Lambda$ give distinct points of the plane.

For a concrete example, take $J=1$, two positions in one list and
weights $1,10$. The images of the nine vectors, grouped according to
their last entry, are
\begin{equation}
 \underbrace{-11,-10,-9}_{a_1=-1},\qquad
 \underbrace{-1,0,1}_{a_1=0},\qquad
 \underbrace{9,10,11}_{a_1=1}.
 \label{tr:example}
\end{equation}
If we add $-1/2$ to every number, the first positive value occurs at
$a=(1,0)$. Every vector from $(1,0)$ onwards has positive sign
after this shift. Every earlier vector has negative sign.

\subsection{Moving the cut where the sign changes}

Fix $\xi=(\xi_1,\xi_2)\in\mathbb R^2$. We may discard those $\xi$ for
which $\xi_i+d^i(a)=0$ for some $i$ and some $a\in\Lambda_0$. These
exceptional points belong to finitely many straight lines of planar
measure zero.

On list $i$, call the first vector for which $\xi_i+d^i(a)>0$ the
vector $u_i$. If the entire list of values is positive, $u_i$ is the
first vector in the box. If all values are negative, choose a vector
strictly above the box, for example $(0,\ldots,0,J+1)$.
The order calculation implies that
\begin{equation}
 \operatorname{sgn}\big(\xi_i+d^i(\alpha_i)\big)
 =\sigma(\alpha_i-u_i),\qquad \alpha_i\in\Lambda_0 .
 \label{tr:cut}
\end{equation}
Indeed, the last nonzero entry of $\alpha_i-u_i$ is negative before
the cut and positive after it. At the first positive vector itself the
difference is zero. This is exactly where $\sigma(0)=+1$ is needed.

Define $u=(u_1,u_2)$ and introduce the actual planar multipliers at
the translated points,
\begin{equation}
 t_i(\alpha)=-\mathrm i\operatorname{sgn}(\xi_i+d^i(\alpha_i))
 =t_i^\circ(\alpha-u).
 \label{tr:actual}
\end{equation}
Form the following finite matrix on the original box $\Lambda$,
\begin{equation}
 M_\xi(\beta,\alpha)=
 \widehat P(\beta-\alpha)
 \prod_{i=1}^2\big(t_i(\alpha)-t_i(\beta)\big).
 \label{tr:finite}
\end{equation}
Translation of both indices leaves their difference unchanged.
Consequently \eqref{tr:matrix} and \eqref{tr:actual} identify the entry
in \eqref{tr:finite} with
\begin{equation}
 M_\xi(\beta,\alpha)
 =\langle C_P^{\mathcal H}E_{\alpha-u},E_{\beta-u}\rangle.
 \label{tr:translated}
\end{equation}

A \emph{compression} of an operator to a subspace means that we start
with a vector in that subspace, apply the operator, and project the
answer orthogonally back onto the subspace. Here the subspace is the
span of the $E_{\alpha-u}$ for $\alpha\in\Lambda$. Relabeling this
orthonormal family by $\alpha$ gives precisely $M_\xi$.
Since orthogonal projection cannot increase a norm, we get
\begin{equation}
 \|M_\xi\|_{\ell^2(\Lambda)\to\ell^2(\Lambda)}
 \le \|C_P^{\mathcal H}\|.
 \label{tr:compression}
\end{equation}
The cut may depend on $\xi$. The right side is independent of it.

\subsection{Averaging over all planar translates of the box}

For $z=(x,y)$ and $\omega=(\omega_1,\omega_2)$ the Fourier transform
on the plane is taken in cycles,
\begin{equation}
 \widehat f(\omega)=\int_{\mathbb R^2} f(z)e(-z\cdot\omega)\,dz.
 \label{tr:fourier}
\end{equation}
We first use this formula on integrable square-integrable functions.
Plancherel's theorem says that the transform preserves inner products
and extends to a unitary map on $L^2$. We may therefore take arbitrary
$f,h\in L^2(\mathbb R^2)$ in what follows.

For almost every $\xi$, put the values of their Fourier transforms into
two finite vectors,
\begin{equation}
 f_\xi(\alpha)=\widehat f(\xi+d(\alpha)),
 \qquad h_\xi(\alpha)=\widehat h(\xi+d(\alpha)),
 \qquad \alpha\in\Lambda.
 \label{tr:vectors}
\end{equation}
A change of variables in each summand gives
\begin{equation}
 \begin{aligned}
 \int_{\mathbb R^2}\|f_\xi\|_{\ell^2(\Lambda)}^2\,d\xi
 &=\sum_{\alpha\in\Lambda}\int_{\mathbb R^2}
       |\widehat f(\xi+d(\alpha))|^2\,d\xi\\
 &=|\Lambda|\,\|\widehat f\|_2^2
 =|\Lambda|\,\|f\|_2^2.
 \end{aligned}
 \label{tr:plancherel}
\end{equation}
The same identity holds for $h$. Changes of representatives on null
sets cause no difficulty, since there are only finitely many translates.

Consider the averaged pairing
\begin{equation}
 I_J=\frac{1}{|\Lambda|}\int_{\mathbb R^2}
         \langle M_\xi f_\xi,h_\xi\rangle_{\ell^2(\Lambda)}\,d\xi.
 \label{tr:average}
\end{equation}
First apply \eqref{tr:compression} at each $\xi$. Then apply
Cauchy--Schwarz in $\xi$ and use \eqref{tr:plancherel} twice. This gives
\begin{equation}
 \begin{aligned}
 |I_J|&\le \frac{\|C_P^{\mathcal H}\|}{|\Lambda|}
       \int_{\mathbb R^2}\|f_\xi\|_{\ell^2}\|h_\xi\|_{\ell^2}\,d\xi\\
 &\le \frac{\|C_P^{\mathcal H}\|}{|\Lambda|}
       \big(|\Lambda|\|f\|_2^2\big)^{1/2}
       \big(|\Lambda|\|h\|_2^2\big)^{1/2}\\
 &=\|C_P^{\mathcal H}\|\,\|f\|_2\|h\|_2.
 \end{aligned}
 \label{tr:averagebound}
\end{equation}
This explains the normalization by the number of points in the box.

\subsection{Which planar commutator did we just estimate?}

Expand the pairing in \eqref{tr:average} and fix the difference
$\nu=\beta-\alpha$. For each term make the change of variables
\begin{equation}
 \omega=\xi+d(\alpha),\qquad
 \xi+d(\beta)=\omega+d(\nu).
 \label{tr:change}
\end{equation}
Both sample points are now independent of the choice of $\alpha$.
The two multiplier differences have product
\begin{equation}
 K_\nu(\omega)=
 -\prod_{i=1}^2\left(
 \operatorname{sgn}\omega_i-
 \operatorname{sgn}\big(\omega_i+d^i(\nu_i)\big)\right).
 \label{tr:kern}
\end{equation}
The minus sign is $(-\mathrm i)^2$.
Thus each pair of indices with this difference contributes the same
integral, before division by $|\Lambda|$,
\begin{equation}
 \widehat P(\nu)\int_{\mathbb R^2}K_\nu(\omega)
     \widehat f(\omega)\overline{\widehat h(\omega+d(\nu))}\,d\omega.
 \label{tr:onepair}
\end{equation}
There are exactly $|\Lambda\cap(\Lambda-\nu)|$ possible choices of
$\alpha$, since both $\alpha$ and $\alpha+\nu$ must lie in $\Lambda$.

To interpret this integral, recall that multiplying $f$ by an
exponential translates its Fourier transform,
\begin{equation}
 \widehat{\,e(d(\nu)\cdot z)f(z)\,}(\zeta)
 =\widehat f(\zeta-d(\nu)).
 \label{tr:translation}
\end{equation}
An input frequency $\omega$ therefore goes to $\omega+d(\nu)$.
Commuting this multiplication with $H_i$ attaches the multiplier at
$\omega$ minus the multiplier at $\omega+d(\nu)$. Doing it in both
coordinates attaches $K_\nu(\omega)$. This proves the planar
interpretation of \eqref{tr:onepair} directly.

Define $P_J$ by its coefficients
\begin{equation}
 \widehat P_J(\nu)=w_J(\nu)\widehat P(\nu),
 \qquad w_J(\nu)=\frac{|\Lambda\cap(\Lambda-\nu)|}{|\Lambda|}.
 \label{tr:weight}
\end{equation}
Summing \eqref{tr:onepair} with its multiplicity and dividing by
$|\Lambda|$ now gives an exact identity,
\begin{equation}
 I_J=\langle C^H_{R_dP_J}f,h\rangle.
 \label{tr:exact}
\end{equation}
The only change in the symbol comes from the pairs lost at the boundary
of the finite box.

\subsection{Removing the boundary error and finishing the upper bound}

In one coordinate of the integer box, an integer displacement $m$
leaves $\max(2J+1-|m|,0)$ admissible starting points. The choices in
different coordinates are independent in the counting sense. Hence,
writing $v_+=\max(v,0)$,
\begin{equation}
 w_J(\nu)=\prod_{i=1}^2\prod_{j=0}^r
 \left(1-\frac{|\nu_{i,j}|}{2J+1}\right)_+ .
 \label{tr:count}
\end{equation}
For every fixed $\nu$ this tends to one. Since $\Gamma$ is finite, the
convergence is uniform for $\nu\in\Gamma$.

For any bounded planar symbol $b$, the four terms of the iterated
commutator each have norm at most $\|b\|_\infty$, because multiplication
has that norm and both Hilbert transforms have norm one. By linearity,
\begin{equation}
 \begin{aligned}
 \|C^H_{R_dP}-C^H_{R_dP_J}\|
 &\le 4\|R_d(P-P_J)\|_\infty\\
 &\le 4\sum_{\nu\in\Gamma}(1-w_J(\nu))|\widehat P(\nu)|\\
 &\le 4B_0|\Gamma|\max_{\nu\in\Gamma}(1-w_J(\nu)).
 \end{aligned}
 \label{tr:removal}
\end{equation}
The zero polynomial is immediate, so we can take $\Gamma$ nonempty.
First choose $J$ so the last line is at most $\epsilon$. Then take
$R>2J+1$. Equations \eqref{tr:averagebound} and \eqref{tr:exact}
give $\|C^H_{R_dP_J}\|\le\|C^{\mathcal H}_P\|$ by taking the supremum
over unit vectors $f,h$. Adding \eqref{tr:removal} proves
\eqref{tr:uniform}. Neither choice used the test functions.

\subsection{The lower bound by small squares in frequency space}

For this direction we start with two angular test functions $F,G$ of
norm one, each with only finitely many Fourier coefficients. Denote
their frequency sets by $A_F,A_G$. We need to keep track also of the
frequencies produced when $F$ is multiplied by $P$. The relevant finite
set is
\begin{equation}
 \mathcal E=A_F\cup A_G\cup(A_F+\Gamma)\cup\{0\},
 \qquad A_F+\Gamma=\{\alpha+\nu:\alpha\in A_F,\ \nu\in\Gamma\}.
 \label{tr:relevant}
\end{equation}
Choose a box containing $\mathcal E$. For sufficiently large $R$ the
order calculation in \eqref{tr:dominance} holds on this entire box.
In particular, comparison with zero shows that for any nonzero list
$\alpha_i$ occurring here,
\begin{equation}
 \operatorname{sgn}d^i(\alpha_i)=\sigma(\alpha_i).
 \label{tr:sign}
\end{equation}

For these fixed weights, choose $\delta>0$ smaller than every nonzero
distance between two scalar values $d^i(\alpha_i)$ on the same list
from $\mathcal E$. Zero was included to control distances to the axes.
If there are no positive distances to consider, any $\delta>0$ works.
Put
\begin{equation}
 Q_\alpha=d(\alpha)+(0,\delta)^2,\qquad
 v_\alpha=\delta^{-1}\mathbf 1_{Q_\alpha}.
 \label{tr:squares}
\end{equation}
Each square has area $\delta^2$, so $\|v_\alpha\|_2=1$.
Distinct squares are disjoint, since distinct indices differ in at
least one list. On each square both frequency signs agree with the
angular signs. In particular, a zero list gives the interval
$(0,\delta)$ in that coordinate. This explains why the square extends
to the right and upwards from its corner.

Choose planar functions by specifying their Fourier transforms,
\begin{equation}
 \widehat f=\sum_{\alpha\in A_F}\widehat F(\alpha)v_\alpha,
 \qquad
 \widehat h=\sum_{\beta\in A_G}\widehat G(\beta)v_\beta.
 \label{tr:rebuild}
\end{equation}
Orthogonality and Plancherel give $\|f\|_2=\|F\|_2=1$ and
$\|h\|_2=\|G\|_2=1$. For every $\nu\in\Gamma$ we have
\begin{equation}
 Q_\alpha+d(\nu)=Q_{\alpha+\nu},
 \qquad
 \int v_\alpha(\omega)\overline{v_\beta(\omega+d(\nu))}\,d\omega
 =\mathbf 1_{\{\beta=\alpha+\nu\}}.
 \label{tr:connect}
\end{equation}
Indeed, if the two translated squares agree, the integral is their area
times $\delta^{-2}$, which is one. Otherwise the integral is zero.
Together with the sign agreement this reproduces every entry of
\eqref{tr:matrix}. We conclude that
\begin{equation}
 \langle C^H_{R_dP}f,h\rangle
 =\langle C^{\mathcal H}_P F,G\rangle.
 \label{tr:recovered}
\end{equation}

The square side $\delta$ may depend on $d$. This is harmless because
the planar norm is a supremum over all unit vectors for those weights.
For each fixed polynomial pair $F,G$, \eqref{tr:recovered} holds for all
sufficiently large $R$. Hence
\begin{equation}
 \liminf_{R\to\infty}\|C^H_{R_dP}\|
 \ge |\langle C^{\mathcal H}_P F,G\rangle|.
 \label{tr:liminf}
\end{equation}
Finite Fourier sums are dense in angular $L^2$, and the angular
commutator is bounded by $4\|P\|_\infty$. We can therefore approximate
any two unit vectors by normalized finite sums and pass to the limit
in their pairing. Taking the supremum in \eqref{tr:liminf} proves the
lower bound. Together with \eqref{tr:uniform}, this completes the proof
of Lemma~\ref{tr:period}.

\section{Constructing real Schwartz symbols on the plane}
\label{tr:schwartz}

We now apply Lemma~\ref{tr:period} to the tree. There are two points
to address before we obtain the symbol in Theorem~\ref{ang:main}.
The angular strip indicator in \eqref{ang:angular} has infinitely many
Fourier coefficients, so we first approximate it by a polynomial.
The subsequent substitution produces a periodic function, so we also
need to arrange decay at infinity. We will keep track of the
commutator norm during both steps.

\subsection{What the initial position of each list does}

Keep the tree fixed. Write $\mathcal L$ for the leaf set and reserve
$L$ for a length. Choose
\begin{equation}
 0<e_0<\tfrac14,\qquad L\in\mathbb N,\qquad L>4.
 \label{tr:L}
\end{equation}
At the initial position of each list use the function on $\mathbb T$
defined by
\begin{equation}
 g(t)=\mathbf 1_{\{Lt\in[-e_0,\,1+e_0]+L\mathbb Z\}} .
 \label{tr:g}
\end{equation}
Changing a representative of $t$ by an integer changes $Lt$ by an
integer multiple of $L$, so the definition is unambiguous. After
substitution $t=x/L$, the factor $g(x/L)$ equals one precisely on
the intervals
\begin{equation}
 [mL-e_0,mL+1+e_0],\qquad m\in\mathbb Z .
 \label{tr:intervals}
\end{equation}
The product $g(x/L)g(y/L)$ selects a periodic collection of squares.
The square around $[0,1)^2$ has a margin of width $e_0$ along each side.
This margin allows us to smooth the indicator while keeping its value
close to one throughout $[0,1)^2$.

\subsection{Fej\'er averaging in every angular variable}

Fix an integer $D\ge 2$. The Fej\'er kernel of order $D$ on $\mathbb T$
is
\begin{equation}
 F_D(t)=\frac1D\left|\sum_{j=0}^{D-1}e(jt)\right|^2
 =\sum_{|m|<D}\left(1-\frac{|m|}{D}\right)e(mt).
 \label{tr:fejer}
\end{equation}
To see the second equality, multiply the sum by its conjugate. A
difference $m=j-k$ occurs exactly $D-|m|$ times when $|m|<D$.
The first formula shows that $F_D$ is nonnegative. The second shows
that $F_D$ is even and has integral one, since its constant coefficient
is one.

For any bounded function $h$ on the circle, convolution with this
kernel is the average
\begin{equation}
 (h*F_D)(t)=\int_{\mathbb T}h(t-v)F_D(v)\,dv.
 \label{tr:convolution}
\end{equation}
For the exponential $e(mt)$ this average is $e(mt)\widehat F_D(m)$.
Thus convolution keeps just frequencies $|m|<D$ and multiplies them
by the weights in \eqref{tr:fejer}. It also preserves the bounds
$0\le h\le1$ when they hold.

The averaging becomes concentrated near zero as $D$ increases. Indeed,
if $t$ has distance at least $\gamma\in(0,1/2)$ from the integers,
the geometric sum in \eqref{tr:fejer} gives
\begin{equation}
 F_D(t)=\frac{\sin^2(\pi Dt)}{D\sin^2(\pi t)}
 \le\frac{1}{D\sin^2(\pi\gamma)}.
 \label{tr:concentration}
\end{equation}
In particular, the mass outside any fixed neighborhood of zero tends
to zero. Two successive averages have the same concentration property.
For their sum to have distance at least $\gamma$ from zero on the
circle, at least one of the two displacements must have distance at
least $\gamma/2$. This will be useful for the strip profiles.

For a vector $v$ of $2(r+1)$ angles put
$\Phi_D(v)=\prod_j F_D(v_j)$, taking one factor at every angular
position of both lists. Let $P$ be the product Fej\'er mean
\begin{equation}
 P(z)=\int_{\mathbb T^{2(r+1)}} B_a^\circ(z-v)\Phi_D(v)\,dv,
 \qquad z\in\mathbb T^{2(r+1)}.
 \label{tr:mean}
\end{equation}
This is a trigonometric polynomial on the two lists with all entries
of its frequency indices in $\{-D+1,\ldots,D-1\}$.

\subsection{Why smoothing preserves the angular upper bound}

Write $\tau_v f(z)=f(z-v)$ for translation of a function on the
torus. Translation preserves $L^2$ norms and its inverse is $\tau_{-v}$.
On each character it acts by a scalar of modulus one. It therefore
commutes with both angular Hilbert transforms, since they too act by
scalars on characters. Also,
\begin{equation}
 M_{\tau_v B_a^\circ}=\tau_v M_{B_a^\circ}\tau_{-v}.
 \label{tr:multtrans}
\end{equation}
Inserting this equality into the two commutators and commuting
translations past the transforms gives
\begin{equation}
 C_{\tau_v B_a^\circ}^{\mathcal H}
 =\tau_v C_{B_a^\circ}^{\mathcal H}\tau_{-v}.
 \label{tr:unitary}
\end{equation}
This is a unitary conjugation, that is, an isometric change of
coordinates on the input followed by the inverse change on the output.
It preserves the operator norm.

For fixed test functions the commutator pairing is linear in the
symbol. Inserting \eqref{tr:mean} averages the pairings in
\eqref{tr:unitary}. The exchange of integrals is justified by the
boundedness of $B_a^\circ$ and Cauchy--Schwarz for the two $L^2$
factors in each of the four terms. As $\Phi_D$ has integral one,
\eqref{ang:bound} yields
\begin{equation}
 \|C_P^{\mathcal H}\|
 \le\int\Phi_D(v)\|C_{\tau_v B_a^\circ}^{\mathcal H}\|\,dv
 =\|C_{B_a^\circ}^{\mathcal H}\|
 \le15A.
 \label{tr:smoothed-bound}
\end{equation}

\subsection{Computing the smoothed polynomial one factor at a time}

For use in the subsequent formulas put
\begin{equation}
 g_D=g*F_D,\qquad
 \psi=\mathbf 1_{[0,p)}*F_D*F_D,\qquad
 \kappa=1-\frac1D,\qquad s=\frac{\kappa^2}{2}.
 \label{tr:profiles}
\end{equation}
From here on $s$ by itself denotes this scalar. Subscripts such as
$s_v$ and $s'_k$ still denote angular variables. The scalar $s$ tends
to $1/2$ as $D$ increases.

In a summand for a fixed leaf $k$, different factors use disjoint
angular positions. Thus the product integral factors into separate
averages. The two initial positions give $g_D(s_0)g_D(t_0)$. At vertex
$v$, abbreviate $h=\mathbf 1_{[0,p)}$. Smoothing the difference
variable gives
\begin{equation}
 \begin{aligned}
 &\int_{\mathbb T^2}
 h\big((s_v-u)-(t_v-v')\big)F_D(u)F_D(v')\,du\,dv'\\
 &\qquad=\int_{\mathbb T^2}
 h(s_v-t_v-u-v')F_D(u)F_D(v')\,du\,dv'
 =\psi(s_v-t_v).
 \end{aligned}
 \label{tr:double}
\end{equation}
We changed $v'$ to $-v'$ and used evenness of $F_D$. This explains
the two convolutions in $\psi$.

The sine at the two carrier positions is a linear combination of
$e(s'_k+t'_k)$ and $e(-s'_k-t'_k)$. Both frequencies $1,-1$ get
the same factor $\kappa$ at each position. Consequently the sine
acquires the factor $\kappa^2$. Averaging over an unused variable
leaves a summand unchanged because the kernel has mass one. Putting
everything together,
\begin{equation}
 P=\kappa^2g_D(s_0)g_D(t_0)
 \sum_{k\in\mathcal L} a_k
 \left(\prod_{v\in[k]}\psi(s_v-t_v)\right)
 \sin\big(2\pi(s'_k+t'_k)\big).
 \label{tr:smoothed}
\end{equation}

\subsection{Two substitutions of the same polynomial}

Choose a dyadic integer $N>1$, that is, a power of two.
Use the positions of the expanded lists, which include the carrier
immediately following every leaf. Thus if the positions of vertex $v$
in the horizontal and vertical lists are $i(v),j(v)$, the positions
of the carriers for leaf $k$ are $i(k)+1,j(k)+1$.

We make two choices of weights, indexed by $\ell=1,2$. In either list
assign to position $m$ the number
\begin{equation}
 d_m^{(\ell)}=
 \begin{cases}
 1/L,&m=0,\\
 N^m,&m\text{ is a vertex position},\\
 \ell N^m,&m\text{ is a carrier position}.
 \end{cases}
 \label{tr:weights}
\end{equation}
The positions occupied by a given vertex can differ between the two
lists. Each ratio of successive weights is at least $N/2$.
Thus both choices satisfy \eqref{tr:ratios} as $N\to\infty$.

The vertex variables give the difference and the smoothed path product
\begin{equation}
 \theta_v=N^{i(v)}x-N^{j(v)}y,\qquad
 m_k^D=\prod_{v\in[k]}\psi(\theta_v).
 \label{tr:paths}
\end{equation}
The superscript $D$ records the smoothing order. In particular,
$0\le m_k^D\le1$. At the carrier positions put
\begin{equation}
 \lambda_k=N^{i(k)+1},\qquad \mu_k=N^{j(k)+1},
 \qquad \omega_k=\lambda_kx+\mu_ky.
 \label{tr:frequencies}
\end{equation}
The argument of the carrier sine is then $2\pi\ell\omega_k$.

For instance, return to the lists in \eqref{ang:listex1} and
\eqref{ang:listex2}. The root $o$ is at position $1$ in both lists.
The first horizontal leaf $k_0$ has positions $2$ and $8$, and its
carriers have positions $3$ and $9$. Hence the path and its carrier give
\begin{equation}
 m_{k_0}^D=\psi(Nx-Ny)\psi(N^2x-N^8y),
 \qquad \omega_{k_0}=N^3x+N^9y.
 \label{tr:examplepath}
\end{equation}
Each term of $\omega_{k_0}$ has one additional power of $N$ compared
with the last vertex term in its own coordinate.

In general we obtain the two periodic symbols
\begin{equation}
 b^{(\ell)}=R_{d^{(\ell)}}P
 =\kappa^2g_D(x/L)g_D(y/L)
 \sum_{k\in\mathcal L}a_k m_k^D\sin(2\pi\ell\omega_k).
 \label{tr:twosymbols}
\end{equation}
Indeed all frequencies in each variable are integer multiples of
$1/L$ since $L$ and $N$ are integers. The two symbols share all their
vertex factors. The change from $\ell=1$ to $\ell=2$ doubles just the
carrier frequencies.

For $A\le1$, \eqref{tr:smoothed} gives
$|\widehat P(\nu)|\le\|P\|_\infty\le|\mathcal L|$. The frequency set
is contained in a fixed box once the tree and $D$ are fixed. By
\eqref{tr:smoothed-bound} the angular operator norm is at most $15$.
Taking $\epsilon=1$ in \eqref{tr:uniform} bounds each of the two
planar commutator norms by $15+1=16$ for the same sufficiently
large choice of $N$, uniformly over such weights. More precisely, when $A>0$, apply this argument to
the normalized vector $a/A$ and multiply the answer by $A$. When $A=0$
both symbols vanish. Thus, writing $b$ for the average of the two
symbols, we have
\begin{equation}
 b=\frac{b^{(1)}+b^{(2)}}{2},
 \qquad
 \|C_b^H\|\le\frac{\|C_{b^{(1)}}^H\|+\|C_{b^{(2)}}^H\|}{2}
 \le16A .
 \label{tr:periodic-bound}
\end{equation}
There is a reason to use both terms. When we take the squared absolute
value of the positive-frequency part of a carrier, we will encounter
\begin{equation}
 |e(\omega_k)+e(2\omega_k)|^2
 =2+e(\omega_k)+e(-\omega_k).
 \label{tr:beat}
\end{equation}
In particular a positive difference frequency remains. A single
exponential has squared absolute value one.

\subsection{A factor giving rapid decay at infinity}

We want the central square to remain visible while the distant
periodic copies contribute little. We will multiply $b$ by a slowly
varying function with very small Fourier support. Here is an explicit
way to obtain it.

Take a nonnegative even smooth function $\chi$ of integral one whose
support is a compact subset of $(-1/8,1/8)^2$. For instance one can
normalize the product of two copies of the function equal to
$\exp(-1/(1-256t^2))$ for $|t|<1/16$ and zero elsewhere.
Set
\begin{equation}
 h(z)=\int_{\mathbb R^2}\chi(\xi)e(z\cdot\xi)\,d\xi,
 \qquad \eta(z)=h(z)^2.
 \label{tr:eta}
\end{equation}
Evenness makes $h$ real, and $h(0)=1$. Differentiating in $z$
inserts powers of $\xi$ in the integral. Integrating by parts in
$\xi$ as often as desired then gives rapid decay for $h$ and each of
its derivatives. Thus $h$ and $\eta$ are Schwartz functions. Squaring
makes $\eta$ nonnegative and gives
\begin{equation}
 \widehat\eta=\chi*\chi\ge0,\qquad
 \operatorname{supp}\widehat\eta\subset(-1/4,1/4)^2,
 \qquad \|\widehat\eta\|_1=\left(\int\chi\right)^2=1.
 \label{tr:etasupport}
\end{equation}
The support inclusion follows because each coordinate in a sum of
two support points has magnitude less than $1/4$. Also
$|h(z)|\le\int\chi=1$, so $0\le\eta\le1$ and $\eta(0)=1$.

Let $\eta_L(z)=\eta(z/\sqrt L)$. In two dimensions the Fourier scaling
formula, obtained by substituting $z=\sqrt L\,u$ in the integral, gives
\begin{equation}
 \widehat{\eta_L}(\xi)=L\widehat\eta(\sqrt L\,\xi),\qquad
 \|\widehat{\eta_L}\|_1=1,\qquad
 \operatorname{supp}\widehat{\eta_L}
 \subset\left(-\frac{1}{4\sqrt L},\frac{1}{4\sqrt L}\right)^2.
 \label{tr:scaled}
\end{equation}
The scale $\sqrt L$ grows large compared to the unit square and
remains small compared to the distance $L$ between periodic copies.

We can now specify the slow factor and the desired symbol,
\begin{equation}
 w(x,y)=\eta_L(x,y)g_D(x/L)g_D(y/L),
 \label{tr:window}
\end{equation}
\begin{equation}
 B_a=\eta_L b
 =s\,w\sum_{k\in\mathcal L}a_k m_k^D
 \big[\sin(2\pi\omega_k)+\sin(4\pi\omega_k)\big].
 \label{tr:symbol}
\end{equation}
The factor $1/2$ in $s=\kappa^2/2$ came from the average in
\eqref{tr:periodic-bound}. The function $b$ is a finite sum of exponentials,
so all its derivatives are bounded for the fixed parameters.
The product rule therefore shows that $B_a$ is Schwartz. It is real,
and dependence on the vector $a$ is real linear.

\subsection{The frequency separation needed for localization}

Multiplication by $\eta_L$ takes place \emph{inside} the symbol of a
commutator. We must check the operator estimate again.

\begin{lemma}[Upper bound for the localized symbol]\label{tr:upper}
For the preceding choices and every sufficiently large dyadic $N$,
\begin{equation}
 \|C_{B_a}^H\|\le64A.
 \label{tr:localized-bound}
\end{equation}
The same lower bound on $N$ works for all real leaf weights.
\end{lemma}

We first show that every frequency $\gamma=(\gamma_1,\gamma_2)$
appearing in the periodic polynomial $b$ satisfies
\begin{equation}
 |\gamma_1|\ge1,\qquad |\gamma_2|\ge1 .
 \label{tr:gap}
\end{equation}
Here a frequency of $b$ is a vector $\gamma$ for which the exponential
$e(\gamma\cdot z)$ has nonzero coefficient. Fix a leaf $k$ and a
harmonic $\ell$. The horizontal frequency of any term in the expansion
of \eqref{tr:twosymbols} has the form
\begin{equation}
 \gamma_1=\pm\ell N^{i(k)+1}
 +\sum_{v\in[k]}c_v N^{i(v)}+\frac{c_0}{L},
 \qquad |c_v|,|c_0|\le D-1 .
 \label{tr:gamma}
\end{equation}
Every vertex on the path has position at most $i(k)$, and the
positions are distinct. Hence
\begin{equation}
 \frac{|\gamma_1\mp\ell N^{i(k)+1}|}{N^{i(k)+1}}
 \le (D-1)\left(\frac{1}{N-1}+\frac{1}{LN^{i(k)+1}}\right).
 \label{tr:relgap}
\end{equation}
For large $N$ the right side is below $1/2$. Thus
$|\gamma_1|\ge N^{i(k)+1}/2\ge1$. In the vertical coordinate the
vertex contributions have the opposite signs, but the same bound
on their absolute values works with $j(k)$ replacing $i(k)$.
This proves \eqref{tr:gap}. This argument uses only the possible
frequencies and is independent of the weights.

\subsection{One small modulation and its effect on a quadrant}

For $\xi\in(-1/4,1/4)^2$ let
\begin{equation}
 U_\xi f(z)=e(\xi\cdot z)f(z),\qquad b_\xi(z)=e(\xi\cdot z)b(z).
 \label{tr:modulation}
\end{equation}
The map $U_\xi$ is called modulation. It preserves $L^2$ norms and
translates frequencies by $\xi$. We claim that
\begin{equation}
 \|C^H_{b_\xi}\|\le4\|C^H_b\|.
 \label{tr:modgoal}
\end{equation}

For any measurable frequency set $E$, write $\Pi_E$ for the orthogonal
projection that multiplies the Fourier transform by $\mathbf 1_E$.
If $Q$ is any of the four open quadrants, $-Q$ denotes the opposite
one. The block identity \eqref{sib:block}, expressed using actual
frequency signs, says
\begin{equation}
 \|C^H_b\|=4\max_Q\|\Pi_{-Q}M_b\Pi_Q\|.
 \label{tr:block}
\end{equation}
The signs of the frequencies and those labeling the eigenvalues
$\mathrm i\sigma$ are reversed because $H$ has multiplier
$-\mathrm i\operatorname{sgn}$. Taking opposite quadrants is the same
operation with either labeling.

Fix the input quadrant $Q$. Since $M_{b_\xi}=U_\xi M_b$, applying
$U_{-\xi}$ to the output gives
\begin{equation}
 \|\Pi_{-Q}M_{b_\xi}\Pi_Q\|
 =\|U_{-\xi}\Pi_{-Q}U_\xi M_b\Pi_Q\|
 =\|\Pi_{-Q-\xi}M_b\Pi_Q\|.
 \label{tr:undo}
\end{equation}
The input quadrant is unchanged. The output quadrant now has its
corner at $-\xi$. We need to estimate this last operator in terms
of the blocks whose two quadrants have a common corner.

\subsection{Separating the two half-lines in a single coordinate}

Consider first an input half-line $I=(0,\infty)$ and the output
half-line $O=(-\infty,c)$, where $c=-\xi_i$ and $|c|<1/4$. We ignore
endpoints, which have measure zero. A \emph{separating cut} is a number
such that the input lies on one side of it and the output lies on the
other. If $c\le0$, zero is already a separating cut.

If $c>0$, the overlap is $E=(0,c)$. Split the input into $(c,\infty)$
and $E$. On the first part, every output in $O$ lies to the left of
the cut $c$. For the second part observe that multiplication by $b$ is
a finite sum of frequency translations by $\gamma$. An input point and
an output point both in $E$ would have coordinate difference less
than $c<1$. Equation \eqref{tr:gap} excludes every such translation.
Thus an input in $E$ can give output in $O$ only in $(-\infty,0)$.

For clarity, let $\Pi_I^{(i)}$ impose the indicated interval on
coordinate $i$ alone. With $0<c<1/4$ the preceding argument gives the
operator identity
\begin{equation}
 \begin{aligned}
 \Pi_{(-\infty,c)}^{(i)} M_b\Pi_{(0,\infty)}^{(i)}
 ={}&\Pi_{(-\infty,c)}^{(i)} M_b\Pi_{(c,\infty)}^{(i)}\\
 &+\Pi_{(-\infty,0)}^{(i)} M_b\Pi_{(0,c)}^{(i)} .
 \end{aligned}
 \label{tr:intervalsplit}
\end{equation}
The cuts are $c$ for the first summand and $0$ for the second.
For instance, if $c=1/8$, input frequency $1/16$ cannot go to any
point of $(0,1/8)$ because that would require a shift smaller than
$1/8$ in absolute value. The same reasoning, with the inequalities
reversed, treats the negative input half-line. Formally, replace the
frequency coordinate by its negative. This preserves \eqref{tr:gap}.

\subsection{Two coordinates, at most four pieces, and the final average}

Apply the preceding split first in the horizontal coordinate and then
in the vertical coordinate. The argument excluding overlap in one
coordinate remains true under any further input and output restrictions
in the other. Hence \eqref{tr:undo} involves a sum of at most
$2\cdot2=4$ operators of the form $\Pi_F M_b\Pi_E$. For each such
operator its two cuts give a vector $a_*=(a_{*,1},a_{*,2})$ satisfying
\begin{equation}
 E\subset a_*+Q,\qquad F\subset a_*-Q .
 \label{tr:inclusions}
\end{equation}
The vector may depend on the piece. The projections on $E$ and $F$
are restrictions of those on the indicated quadrants. Consequently,
\begin{equation}
 \begin{aligned}
 \|\Pi_F M_b\Pi_E\|
 &\le\|\Pi_{a_*-Q} M_b\Pi_{a_*+Q}\|\\
 &=\|U_{a_*}\Pi_{-Q} M_b\Pi_Q U_{-a_*}\|\\
 &=\|\Pi_{-Q}M_b\Pi_Q\|
 \le\tfrac14\|C_b^H\|.
 \end{aligned}
 \label{tr:onepiece}
\end{equation}
The middle equality uses the fact that $U_{a_*}$ commutes with
$M_b$, since both are multiplications in the physical variables.
Thus moving both cuts together has no cost. Summing over at most four
pieces bounds the norm in \eqref{tr:undo} by $\|C_b^H\|$. Taking the
maximum over $Q$ and using \eqref{tr:block} for $b_\xi$ proves
\eqref{tr:modgoal}.

Finally Fourier inversion and \eqref{tr:scaled} express the localized
symbol as an average of the modulated symbols,
\begin{equation}
 B_a(z)=\eta_L(z)b(z)
 =\int_{\mathbb R^2}\widehat{\eta_L}(\xi)b_\xi(z)\,d\xi .
 \label{tr:inversion}
\end{equation}
The density is nonnegative, has integral one, and vanishes outside
the range of modulations we just treated. As in the angular averaging
argument, insert this identity in the pairing with two fixed unit
vectors. Each of the four terms is absolutely integrable by
Cauchy--Schwarz and $\|\widehat{\eta_L}\|_1=1$. Taking the supremum
over the vectors now gives
\begin{equation}
 \|C_{B_a}^H\|
 \le\int\widehat{\eta_L}(\xi)\|C_{b_\xi}^H\|\,d\xi
 \le 4\|C_b^H\|\le4\cdot16A=64A.
 \label{tr:final}
\end{equation}
This proves Lemma~\ref{tr:upper}. Since \eqref{sib:bounds} gives
$4A\le\|C^S_{b_a}\|$, we have obtained the upper estimates in
Theorem~\ref{ang:main},
\begin{equation}
 \|C^H_{B_a}\|\le64A\le16\|C^S_{b_a}\|.
 \label{tr:comparison}
\end{equation}
To recover the lower estimate and compute the two BMO norms we next
need to see where the wavelet coefficients of \eqref{tr:symbol} lie.

\section{The Meyer wavelet and the four leading scale pairs}
\label{wav:start}

Recall the two parts of the Haar calculation. For one fixed leaf we knew exactly
which rectangles carried coefficients, and we knew the magnitude of each coefficient
divided by the square root of the area of its rectangle. The packing argument used
just these two pieces of information. We will recover them for the planar symbol
in \eqref{tr:symbol}.

There is a new point here. A smooth wavelet indexed by a rectangle $R$ can be
nonzero far outside $R$. What does it mean to count a coefficient inside a set
$\Omega$? We look at the location of the \emph{index} $R$. The integral defining
that coefficient is still taken over the whole plane. In particular we must
estimate the error we make when we use the value of a function at the center of
$R$ in place of its values throughout the integral.

\subsection{A real Meyer wavelet and its normalization}
\label{wav:wavelet}

We use the wavelet formulation of product BMO as in \cite[Sections~2--3]{FL}.
Since we want the leading constants for both norms, we specify the wavelet and
the locations of its translates. Frequencies are measured in cycles. Thus our
one-dimensional conventions are
\begin{equation}
 e(t)=\exp(2\pi i t),\qquad
 \widehat f(\xi)=\int_{\mathbb R} f(x)e(-x\xi)\,dx .
 \label{wav:fourier}
\end{equation}
In two dimensions the exponent uses $x\xi+y\zeta$ in place of $x\xi$.

\subsubsection*{Building the Fourier transform}

First choose a smooth function $\nu$ which increases from $0$ to $1$ on
$[0,1]$, with all derivatives of positive order zero at both endpoints.
This last property is what we mean by being \emph{flat} at the endpoints.
We also require
\begin{equation}
 \nu(t)+\nu(1-t)=1 \qquad (0\le t\le 1).
 \label{wav:nu}
\end{equation}
For example, let $\chi(t)=\exp(-1/(t(1-t)))$ for $0<t<1$ and set $\chi=0$
elsewhere. Put
\begin{equation}
 \nu(t)=\frac{\displaystyle\int_{-\infty}^t\chi(v)\,dv}
              {\displaystyle\int_{\mathbb R}\chi(v)\,dv}.
 \label{wav:nu-example}
\end{equation}
The symmetry $\chi(1-v)=\chi(v)$ gives \eqref{wav:nu} by a change of variable.

For $1/3\le t\le 2/3$ define two pieces of one function $u$ by
\begin{equation}
 u(t)=\sin\!\left(\frac{\pi}{2}\nu(3t-1)\right),
 \qquad
 u(2t)=\cos\!\left(\frac{\pi}{2}\nu(3t-1)\right).
 \label{wav:u}
\end{equation}
The first formula defines $u$ on $[1/3,2/3]$. The second defines $u$ on
$[2/3,4/3]$. The first gives $1$ at its right endpoint and the second gives
$1$ at its left endpoint. All their derivatives of positive order vanish
there. The values at the two outside endpoints are zero, again with all
derivatives zero. We may therefore set $u=0$ outside $[1/3,4/3]$ and get
a smooth function.

Define $\varphi$ by its Fourier transform, and for each dyadic interval $I$
with center $c(I)$ set
\begin{equation}
 \widehat\varphi(\xi)=u(|\xi|),\qquad
 \varphi_I(x)=|I|^{-1/2}\varphi\!\left(\frac{x-c(I)}{|I|}\right).
 \label{wav:def}
\end{equation}
The transform is real and even, so $\varphi$ is real and even. It is a
Schwartz function since its transform is smooth and compactly supported.
For instance, each integration by parts in Fourier inversion gains one power
of decay in $x$. Also $\int_{\mathbb R}\varphi=\widehat\varphi(0)=0$.

We need two features of this choice. First, the $\varphi_I$ form an
orthonormal basis. Second, we will know the exact values of the transform at
the two frequencies sampled by each sine. We check both features.

\subsubsection*{Three identities for the profile}

Squaring and adding in \eqref{wav:u} gives
\begin{equation}
 u(t)^2+u(2t)^2=1 \qquad (1/3\le t\le 2/3).
 \label{wav:dilation}
\end{equation}
On the same interval the numbers $3t-1$ and $3(1-t)-1$ add up to $1$.
By \eqref{wav:nu} the two angles in the sine formula are complementary.
Consequently
\begin{equation}
 u(1-t)=u(2t),\qquad u(2(1-t))=u(t),\qquad
 u(t)^2+u(1-t)^2=1.
 \label{wav:reflection}
\end{equation}
For $0\le t\le 1/3$ the two numbers $(1+t)/2$ and $(1-t)/2$ lie in
$[1/3,2/3]$ and add up to one. Apply \eqref{wav:dilation} to each of
them and then \eqref{wav:reflection} to obtain
\begin{equation}
 u(1+t)^2+u(1-t)^2
 =2-u\!\left(\frac{1+t}{2}\right)^2-u\!\left(\frac{1-t}{2}\right)^2=1 .
 \label{wav:outer-reflection}
\end{equation}

\subsubsection*{Why translates at the same scale are orthonormal}

Consider the sum of the squared transforms over integer translates,
\begin{equation}
 \sum_{m\in\mathbb Z}|\widehat\varphi(t+m)|^2=1.
 \label{wav:periodic}
\end{equation}
To verify it, the left side is even and has period one, so we need only
$0\le t\le 1/2$. Up to zero terms, for $0\le t\le 1/3$ the only possible
absolute arguments are $1-t$ and $1+t$, counted with multiplicity. Use
\eqref{wav:outer-reflection}. For $1/3\le t\le 1/2$ the only possible
arguments are $t$ and $1-t$. Use \eqref{wav:reflection}.

Write $I=[jc,(j+1)c)$, where $c$ is a power of two and $j$ is an integer.
A change of variable gives
\begin{equation}
 \widehat{\varphi_I}(\xi)
 =\sqrt c\, e\!\left(-c(j+1/2)\xi\right)u(c|\xi|).
 \label{wav:translate}
\end{equation}
For another interval $I'$ of the same length with index $j'$, use
Plancherel's identity, put $t=c\xi$, and split the line into intervals of
length one. Since $j'-j$ is an integer, the exponential has period one. Thus
\begin{align}
 \langle\varphi_I,\varphi_{I'}\rangle
 &=\int_{\mathbb R} e((j'-j)t)u(|t|)^2\,dt \label{wav:one-scale-a}\\
 &=\int_0^1 e((j'-j)t)
      \sum_{m\in\mathbb Z}|\widehat\varphi(t+m)|^2\,dt \label{wav:one-scale-b}\\
 &=\int_0^1 e((j'-j)t)\,dt
 =\mathbf 1_{\{j=j'\}} . \label{wav:one-scale-c}
\end{align}

\subsubsection*{What happens at neighboring scales}

Now take lengths $c$ and $2c$. With $t=c\xi$ the inner product becomes
\begin{equation}
 \sqrt{2}\int_{\mathbb R}
       e(\gamma t)u(|t|)u(2|t|)\,dt,\qquad
 \gamma=2(j'+1/2)-(j+1/2)=2j'-j+1/2 .
 \label{wav:adjacent}
\end{equation}
The two factors can be nonzero together only on $[1/3,2/3]$ and
$[-2/3,-1/3]$. Subtracting $1$ from each point of the first interval
gives the second. For $t$ in the first interval, \eqref{wav:reflection}
shows that the two factors exchange places,
\begin{equation}
 u(|t-1|)u(2|t-1|)=u(1-t)u(2(1-t))=u(2t)u(t).
 \label{wav:adjacent-product}
\end{equation}
The exponential changes sign because $\gamma$ is an integer plus $1/2$,
\begin{equation}
 e(\gamma(t-1))=e(-\gamma)e(\gamma t)=-e(\gamma t).
 \label{wav:adjacent-sign}
\end{equation}
The integrals therefore cancel. This calculation explains the use of the
centers of the intervals in \eqref{wav:def}. At lengths differing by a
factor of at least four the Fourier supports meet at most at endpoints,
which have measure zero. This proves orthogonality across all scales.

\subsubsection*{Why the system is complete}

We must also check that the closed linear span is all of $L^2(\mathbb R)$.
First take $f$ whose transform vanishes outside an interval $J_0$ away from
zero. We may suppose that the length of $J_0$ is less than half its distance
$a_0>0$ from zero. Only finitely many lengths $c$ occur, because the
condition $1/3\le c|\xi|\le4/3$ for some $\xi\in J_0$ gives both a positive
lower bound and a finite upper bound for $c$. In particular,
\begin{equation}
 c\le\frac{4}{3a_0},\qquad |J_0|<\frac{a_0}{2}<\frac1c.
 \label{wav:short}
\end{equation}
For each such $c$ choose an interval of length $1/c$ containing $J_0$.
On this larger interval the functions $\sqrt c\,e(-cj\xi)$, $j\in\mathbb Z$,
form the usual orthonormal Fourier basis. By \eqref{wav:translate} the
coefficients $\langle f,\varphi_I\rangle$ for $|I|=c$ are exactly the Fourier
coefficients of the function
\begin{equation}
 \widehat f(\xi)u(c|\xi|)e(c\xi/2)
 \label{wav:parseval-function}
\end{equation}
on this interval. The last factor has modulus one. Parseval's identity
for Fourier series gives
\begin{equation}
 \sum_{|I|=c}|\langle f,\varphi_I\rangle|^2
 =\int_{\mathbb R}|\widehat f(\xi)|^2u(c|\xi|)^2\,d\xi .
 \label{wav:parseval-scale}
\end{equation}
For each nonzero $\xi$ choose the unique dyadic $c_0$ with
$1/3\le c_0|\xi|<2/3$. Only $c_0$ and $2c_0$ can give nonzero terms.
By \eqref{wav:dilation},
\begin{equation}
 \sum_{c\in 2^{\mathbb Z}}u(c|\xi|)^2
 =u(c_0|\xi|)^2+u(2c_0|\xi|)^2=1 .
 \label{wav:all-scales}
\end{equation}
Summing \eqref{wav:parseval-scale} now gives
\begin{equation}
 \sum_I|\langle f,\varphi_I\rangle|^2=\|f\|_2^2 .
 \label{wav:complete}
\end{equation}
For an orthonormal system the left side is the squared norm of the projection
onto its closed span. The squared norm of the remainder is zero, so $f$ is
in that span. Such functions together span a dense subspace. Indeed, we can
first truncate an arbitrary $L^2$ transform to $1/m\le|\xi|\le m$ and then
split that set into finitely many intervals satisfying \eqref{wav:short}.
The truncation error tends to zero as $m$ tends to infinity. This proves
completeness.

\subsubsection*{Passing to the plane}

For a dyadic rectangle $R=I\times J$ take
\begin{equation}
 v_R(x,y)=\varphi_I(x)\varphi_J(y),\qquad z_R=(c(I),c(J)).
 \label{wav:tensor}
\end{equation}
These products form an orthonormal basis on the plane. Inner products of
products factor into one-dimensional inner products, and applying Parseval
first in one variable and then in the other gives completeness.

For a measurable set $\Omega$ let the coefficient energy be
\begin{equation}
 \mathcal E(\Omega)=\sum_{R\subset\Omega}
                 |\langle B_a,v_R\rangle|^2 .
 \label{wav:energy}
\end{equation}
We use the following two suprema,
\begin{equation}
 \|B_a\|_{\mathrm{BMO}_{\mathrm{prod}}}^2
 =\sup_\Omega\frac{\mathcal E(\Omega)}{|\Omega|},
 \qquad
 \|B_a\|_{\mathrm{BMO}_{\mathrm{rect}}}^2
 =\sup_Q\frac{\mathcal E(Q)}{|Q|}.
 \label{wav:norms}
\end{equation}
Here $\Omega$ ranges over open sets of finite positive area and $Q$ over
dyadic boxes. For the second supremum an arbitrary bounded rectangle with
sides parallel to the axes gives no larger value. Decompose each side into
maximal dyadic intervals contained in it. Every dyadic subrectangle belongs
to one of the resulting boxes, whose areas add up to the area of the original
rectangle. The same argument applies up to null boundaries. Conversely, one
can surround any dyadic box by open rectangles with arbitrarily small excess
area.

\subsection{Which rectangles give the four main contributions?}
\label{wav:four}

Write the symbol as a sum of individual sine terms by putting
\begin{equation}
 H_k=w m_k^D,\qquad
 B_{k,\ell}=s a_k H_k\sin(2\pi\ell\omega_k),\qquad
 B_a=\sum_{k\in\mathcal L}\sum_{\ell=1}^2 B_{k,\ell}.
 \label{wav:terms}
\end{equation}
Here $H_k$ denotes a function, the slowly varying amplitude of the two
oscillations for leaf $k$. Recall that
\begin{equation}
 \omega_k(x,y)=\lambda_k x+\mu_k y,\qquad
 \lambda_k=N^{i(k)+1},\qquad \mu_k=N^{j(k)+1}.
 \label{wav:freq}
\end{equation}
In the next calculation the tree, $L$, $D$ and the auxiliary smooth functions
are fixed. We let $N$ run through large powers of two. The constants in the
estimates of order $1/N$ may depend on the fixed data. They are uniform over
the locations of the rectangles and over the weights.

\subsubsection*{How slowly does the amplitude vary?}

The frequency support of $w$ lies in a fixed square $[-C_w,C_w]^2$
independent of $N$. Indeed, $\eta(\cdot/\sqrt L)$ has bounded frequency
support and each $g_D$ factor is a finite Fourier sum evaluated at scale
$1/L$. A factor $\psi(\theta_v)$ has frequencies
\begin{equation}
 (mN^{i(v)},-mN^{j(v)}),\qquad |m|\le D-1 .
 \label{wav:vertex-mode}
\end{equation}
Multiplying by such a Fourier mode translates the Fourier transform by
the displayed vector. Since $i(v)\le i(k)$ and $j(v)\le j(k)$ on $[k]$,
the absolute values of the two frequency coordinates of $H_k$ are bounded by
\begin{equation}
 C_w+n(D-1)N^{i(k)},\qquad C_w+n(D-1)N^{j(k)},
 \label{wav:bandwidth}
\end{equation}
respectively. Dividing by $\lambda_k$ and $\mu_k$ gives bounds of order
$1/N$. Thus for some fixed $C$,
\begin{equation}
 \operatorname{supp}\widehat H_k
 \subset [-C\lambda_k/N,C\lambda_k/N]\times[-C\mu_k/N,C\mu_k/N].
 \label{wav:band}
\end{equation}
This is the meaning of the relative bandwidth estimate.

We also need a bound in the space variables. All factors of $H_k$ take
values in $[0,1]$. By the product rule and the chain rule,
\begin{align}
 \|\partial_x H_k\|_\infty
 &\le \|\partial_x w\|_\infty+
       \|\psi'\|_\infty\sum_{v\in[k]}N^{i(v)}
 \le \|\partial_x w\|_\infty+n\|\psi'\|_\infty N^{i(k)}, \label{wav:deriv-x}\\
 \|\partial_y H_k\|_\infty
 &\le \|\partial_y w\|_\infty+n\|\psi'\|_\infty N^{j(k)} . \label{wav:deriv-y}
\end{align}
Consequently
\begin{equation}
 \frac{\|\partial_x H_k\|_\infty}{\lambda_k}
 +\frac{\|\partial_y H_k\|_\infty}{\mu_k}
 =O(1/N).
 \label{wav:derivatives}
\end{equation}

\subsubsection*{Which side lengths are possible?}

For $\ell=1,2$ the two exponentials in the sine translate
$\widehat H_k$ to neighborhoods of the two points
$\pm(\ell\lambda_k,\ell\mu_k)$. By \eqref{wav:translate}, the transform of
$v_R$ can be nonzero only when
\begin{equation}
 1/3\le |I||\xi|\le 4/3,\qquad
 1/3\le |J||\zeta|\le 4/3.
 \label{wav:annuli}
\end{equation}
If the two frequency supports are disjoint, the coefficient is zero by
Plancherel. Put
\begin{equation}
 c=\ell\lambda_k|I|,\qquad c'=\ell\mu_k|J|.
 \label{wav:cc}
\end{equation}
Both numbers are powers of two. On the support of $\widehat B_{k,\ell}$,
the ratio $|\xi|/(\ell\lambda_k)$ differs from one by at most $C/N$.
Take $C/N<1/8$. If $c\le1/4$, then $|I||\xi|\le9/32<1/3$.
If $c\ge2$, then $|I||\xi|\ge7/4>4/3$. The same computation applies to
$c'$. The only possibilities left are
\begin{equation}
 c,c'\in\{1/2,1\}.
 \label{wav:possible}
\end{equation}
In particular $|I|$ lies between $1/(4\lambda_k)$ and $1/\lambda_k$,
and likewise for $|J|$ with $\mu_k$. For distinct leaves the horizontal
frequencies differ by at least a factor $N$ since their positions in the
horizontal list differ. Once $N>4$ these ranges of horizontal lengths
are disjoint. In particular a given $R$ can receive contributions from
at most one leaf.

\subsubsection*{Calculating one coefficient}

Write $x=c(I)+|I|\alpha$ and $y=c(J)+|J|\beta$. The normalized coefficient
is then
\begin{equation}
 \begin{aligned}
 \frac{\langle B_{k,\ell},v_R\rangle}{\sqrt{|R|}}
 ={}& s a_k\int_{\mathbb R^2}
 H_k\bigl(z_R+(|I|\alpha,|J|\beta)\bigr)\varphi(\alpha)\varphi(\beta)\\
 &\hspace{9mm}\cdot
 \sin\!\bigl(2\pi(\ell\omega_k(z_R)+c\alpha+c'\beta)\bigr)\,d\alpha\,d\beta .
 \end{aligned}
 \label{wav:rescale}
\end{equation}
The Jacobian is $|R|$. The factor from the normalized wavelet is
$|R|^{-1/2}$, which explains the remaining $\sqrt{|R|}$ on the left.

Replace $H_k$ in the integral by the constant $H_k(z_R)$. The absolute
difference of the two values of $H_k$ is at most
\begin{equation}
 \|\partial_x H_k\|_\infty |I|\,|\alpha|
 +\|\partial_y H_k\|_\infty |J|\,|\beta|
 \le \frac{C'}{N}(|\alpha|+|\beta|)
 \label{wav:freeze}
\end{equation}
by \eqref{wav:derivatives} and the bounds on the side lengths. Even for
large $\alpha,\beta$ we can use this estimate in the integral since
\begin{equation}
 \int_{\mathbb R^2} (|\alpha|+|\beta|)|\varphi(\alpha)\varphi(\beta)|
       \,d\alpha\,d\beta
 =2\|\varphi\|_1\int_{\mathbb R}|t|\,|\varphi(t)|\,dt<\infty .
 \label{wav:first-moment}
\end{equation}
The replacement therefore costs at most a fixed multiple of $|a_k|/N$.

For the remaining integral write the sine as the imaginary part of an
exponential. By the real, even Fourier transform in \eqref{wav:def},
\begin{equation}
 \int_{\mathbb R^2}\varphi(\alpha)\varphi(\beta)e(c\alpha+c'\beta)
              \,d\alpha\,d\beta
 =\widehat\varphi(-c)\widehat\varphi(-c')=u(c)u(c').
 \label{wav:eval}
\end{equation}
We have proved the coefficient formula
\begin{equation}
 \frac{\langle B_{k,\ell},v_R\rangle}{\sqrt{|R|}}
 =s a_k H_k(z_R)u(c)u(c')\sin(2\pi\ell\omega_k(z_R))
   +O\!\left(\frac{|a_k|}{N}\right).
 \label{wav:coefficient}
\end{equation}

\subsubsection*{Why some of the possible coefficients are small}

By symmetry $\nu(1/2)=1/2$. Setting $t=1/2$ in \eqref{wav:u} gives
\begin{equation}
 u(1/2)=\sin(\pi/4)=1/\sqrt2,\qquad
 u(1)=\cos(\pi/4)=1/\sqrt2 .
 \label{wav:values}
\end{equation}
The product $u(c)u(c')$ in every possible coefficient is therefore $1/2$.

Let the indices of $I,J$ at their respective lengths be $j,j'$. The phase
in cycles at the center of $R$ is
\begin{equation}
 \ell\omega_k(z_R)=c(j+1/2)+c'(j'+1/2).
 \label{wav:center}
\end{equation}
For $c=c'=1$ this equals $j+j'+1$, and for $c=c'=1/2$ it equals
$(j+j'+1)/2$. The sine vanishes in either case. For $c=1/2$ and $c'=1$
the value is $j/2+j'+3/4$, so the sine is $-1$ for even $j$ and $1$ for
odd $j$. Interchanging $c$ and $c'$ gives the same rule with $j'$.

To compare the two harmonics we record the actual lengths in units of
$1/\lambda_k$ and $1/\mu_k$. Thus the pair of numbers recorded is
\begin{equation}
 (\lambda_k|I|,\mu_k|J|)=(c/\ell,c'/\ell).
 \label{wav:units}
\end{equation}
The two unequal choices of $c,c'$ for each of $\ell=1,2$ give the four
pairs
\begin{equation}
 (1/2,1),\quad(1,1/2),\quad(1/4,1/2),\quad(1/2,1/4).
 \label{wav:leading}
\end{equation}
We call these the four \emph{leading scale types}. For each one the absolute
value of the main term of the normalized coefficient is $s|a_k|H_k(z_R)/2$.
The remaining three possible pairs are
\begin{equation}
 (1,1),\quad (1/2,1/2),\quad (1/4,1/4).
 \label{wav:other}
\end{equation}
The middle pair belongs to both harmonics. At this pair the first harmonic
has $c=c'=1/2$ and the second has $c=c'=1$, so both main terms vanish
separately. Only the errors in \eqref{wav:coefficient} remain at the three
pairs in \eqref{wav:other}.

For a fixed leaf and a fixed pair of side lengths, the dyadic rectangles of
those lengths tile the plane. We call them the $k$-tiles of that type.
Different types can cover the same point, but they index different
coefficients. This is why we will add their squared magnitudes.

\section{Inner and outer strips for the smooth amplitudes}
\label{wav:strips}

The packing lemma concerns zero-one tests. The amplitude $H_k=w m_k^D$ can
take intermediate values. Our next task is to construct two families of
tests. Success for the inner tests will force $H_k$ to be close to one on
$Q_0$, and failure of an outer test will force $H_k$ to be small anywhere
in the plane.

\subsubsection*{The factor that localizes the symbol}

Fix a small number $0<\varepsilon<1/10$. We first arrange
\begin{equation}
 0\le w\le1,\qquad
 \inf_{Q_0}w\ge 1-\varepsilon,\qquad
 \int_{\mathbb R^2} w^j=1+O(\varepsilon)\quad (j=2,4).
 \label{wav:weight}
\end{equation}
Recall that $w(x,y)=\eta((x,y)/\sqrt L)g_D(x/L)g_D(y/L)$.
The first bound follows from $0\le\eta\le1$ and the fact that $g_D$ is
an average of a zero-one function with a nonnegative kernel of integral one.

For the other two bounds, temporarily replace $g_D$ by $g$. The product
$g(x/L)g(y/L)$ is then the indicator of the union of the squares
\begin{equation}
 Q_{\mathbf m}=[-e_0,1+e_0]^2+L\mathbf m,\qquad
 \mathbf m\in\mathbb Z^2 .
 \label{wav:copies}
\end{equation}
The central square $Q_{\mathbf 0}$ contains $Q_0=[0,1)^2$ with a margin
$e_0$ on all sides. Its area is $(1+2e_0)^2$. Choose $e_0$ so small that
this area differs from one by at most $\varepsilon$. Next choose $L$ so
large that $\eta(z/\sqrt L)$ is within $\varepsilon/3$ of $\eta(0)=1$
throughout $Q_{\mathbf 0}$.

For $\mathbf m\ne\mathbf 0$ and $z\in Q_{\mathbf m}$, we have
$|z|/\sqrt L\ge c\sqrt L\,|\mathbf m|$ for a fixed $c>0$ and large $L$.
Since $\eta$ decreases faster than any inverse power at infinity and
$0\le\eta\le1$, for $j=2,4$ we have
\begin{equation}
 \sum_{\mathbf m\ne\mathbf 0}
 \int_{Q_{\mathbf m}}\eta(z/\sqrt L)^j\,dz
 \le C L^{-2}\sum_{\mathbf m\ne\mathbf 0}|\mathbf m|^{-4}
 \longrightarrow 0 .
 \label{wav:far}
\end{equation}
The sum converges in dimension two. Increase $L$ so that this contribution
is at most $\varepsilon$.

Keep $e_0,L$ fixed and let $D$ increase. The Fej\'er averages $g_D$ tend
to $g$ away from its discontinuities. The integrands $w^j$ are dominated
by the integrable function $\eta(\cdot/\sqrt L)^j$, so the two integrals
converge by dominated convergence. For $x\in[0,1]$, the point $x/L$ on the
circle stays at least $e_0/L$ from the jumps of $g$. Hence $g_D(x/L)$
tends to one uniformly there. The same holds in $y$. Taking both factors
at least $1-\varepsilon/3$ gives $w\ge(1-\varepsilon/3)^3\ge1-\varepsilon$
on $Q_0$. All these bounds hold for every sufficiently large $D$.

\subsubsection*{Putting each angular variable in a bin}

Choose a power of two $M$ divisible by $q$ such that
\begin{equation}
 \frac{nq}{M}\le\varepsilon .
 \label{wav:M}
\end{equation}
A bin is one of the $M$ consecutive half-open subintervals of $[0,1)$
of length $1/M$. Write $\{t\}=t-\lfloor t\rfloor$ for fractional part.
At a vertex $v$ denote the left endpoints of the two occupied bins by
\begin{equation}
 s_v^0=\frac{\lfloor M\{N^{i(v)}x\}\rfloor}{M},\qquad
 t_v^0=\frac{\lfloor M\{N^{j(v)}y\}\rfloor}{M}.
 \label{wav:bins}
\end{equation}
Each fractional part exceeds its left endpoint by an amount in $[0,1/M)$.
The \emph{difference} of these two errors lies in $(-1/M,1/M)$. In the
circle distance $\operatorname{dist}_{\mathbb T}(s,t)=\min_{m\in\mathbb Z}|s-t-m|$,
this says
\begin{equation}
 \operatorname{dist}_{\mathbb T}(\theta_v,s_v^0-t_v^0)<1/M .
 \label{wav:bin-error}
\end{equation}

Use the binned difference, read modulo one, to define
\begin{align}
 W_v^-&=\mathbf 1_{[2/M,\,p-2/M)}(s_v^0-t_v^0),
 &m_k^-&=\prod_{v\in[k]}W_v^- ,\label{wav:inner-test}\\
 W_v^+&=\mathbf 1_{[-2/M,\,p+2/M)}(s_v^0-t_v^0),
 &m_k^+&=\prod_{v\in[k]}W_v^+ .\label{wav:outer-test}
\end{align}
The part of the outer interval to the left of zero is read at the right end
of $[0,1)$. The inner interval removes a margin of $2/M$ at each endpoint
of $[0,p)$, and the outer interval adds this margin. One unit of $1/M$
allows for \eqref{wav:bin-error}. The other unit keeps us away from the
jumps of the indicator when we smooth it.

For either fixed bin in one coordinate, a uniform bin in the other makes
the difference uniform on the $M$ mesh points. Since $Mp=M/q$ is an
integer, the inner and outer intervals contain precisely $Mp-4$ and $Mp+4$
points. The two success probabilities are therefore
\begin{equation}
 p_-=p-4/M,\qquad p_+=p+4/M .
 \label{wav:p-changes}
\end{equation}
Our choice of $M$ gives $0<p_-<p<p_+<1$. For example, if $q=4$ and
$M=256$, the original interval contains $64$ mesh points, the inner one
contains $60$, and the outer one contains $68$. Changing the fixed bin merely
permutes the possible differences.

\subsubsection*{Which bins can a tile see?}

We explain the probability space for these tests. Partition the plane into
unit squares with integer corners and give each square its uniform probability
measure. Since $N$ is an integer, the integer parts of $x,y$ disappear in
\eqref{wav:bins}. Within a square the fractional parts of $x$ and $y$ give
two independent lists of fair binary digits. Use the terminating expansion
at dyadic points.

Let $M=2^m$ and take $N=2^b>8M$. Multiplication by $N^i$ shifts the binary
point by $bi$ places. Taking the first $m$ fractional digits after this shift
reads precisely the positions
\begin{equation}
 bi+1,\ldots,bi+m .
 \label{wav:positions}
\end{equation}
Since $b>m$, distinct positions in the same list use disjoint blocks. This
proves independence across the vertices for each family of tests. In
particular the area on which $m_k^\pm=1$ in any one unit square is $p_\pm^n$.
We never require the inner and outer tests at the same vertex to be
independent.

Now fix one of the seven scale types in \eqref{wav:leading} and
\eqref{wav:other}. A $k$-tile $R$ of this type prescribes exactly the
first $d_x$ horizontal and $d_y$ vertical fractional digits, where
\begin{equation}
 d_x=b(i(k)+1)+r_x,\qquad
 d_y=b(j(k)+1)+r_y,\qquad r_x,r_y\in\{0,1,2\}.
 \label{wav:tile-depth}
\end{equation}
Indeed $|I|=2^{-r_x}/\lambda_k$ and $|J|=2^{-r_y}/\mu_k$.
For $v\in[k]$ the final horizontal digit read at $v$ has position
\begin{equation}
 bi(v)+m\le bi(k)+m<b(i(k)+1)\le d_x .
 \label{wav:path-ends}
\end{equation}
The corresponding bound holds in the vertical list. Thus the tile fixes
both bins of every vertex on $[k]$. In particular $m_k^-$ and $m_k^+$ are
constant on $R$.

If $v\notin[k]$, then $v$ and the leaf $k$ are incomparable. In one of
the two lists $v$ comes after $k$. The carrier immediately follows $k$ in
that list. If this happens in the horizontal list, $i(v)\ge i(k)+2$, so
the first position read at $v$ satisfies
\begin{equation}
 bi(v)+1\ge b(i(k)+2)+1>b(i(k)+1)+2\ge d_x .
 \label{wav:off-path-start}
\end{equation}
Hence the entire horizontal bin is free. In the other case the vertical bin
is free by the same computation with $j$.

To see joint conditional independence, choose one such free bin for every
off-path vertex. Condition on the tile and on all the opposite bins for
these vertices. The chosen bins are still independent uniform bins, since
their blocks are disjoint and none of their digits have been fixed. For
either sign, every prescribed list of outcomes now has probability
\begin{equation}
 \prod_{v\notin[k]}p_\pm^{\epsilon_v}
                (1-p_\pm)^{1-\epsilon_v},
 \qquad \epsilon_v\in\{0,1\}.
 \label{wav:conditional}
\end{equation}
This number is independent of all the opposite bins. Averaging over them
leaves exactly the same probability conditional on the tile alone.
Thus Lemma~\ref{intro:pack} applies within every unit square, separately
to each scale type and each sign.

\subsubsection*{Comparing the smooth profile with the tests}

Choose $\delta>0$ small enough that
\begin{equation}
 n\delta\le\varepsilon,\qquad q^{n-1}\delta^2\le\varepsilon.
 \label{wav:delta}
\end{equation}
The first inequality controls a product of $n$ factors, and the second
controls the sum of the squared errors over all $q^{n-1}$ leaves.

Recall $\psi=\mathbf 1_{[0,p)}*F_D*F_D$, with convolution on the circle.
We may increase $D$ so that
\begin{equation}
 |\psi(t)-\mathbf 1_{[0,p)}(t)|\le\delta
 \quad\text{if}\quad \operatorname{dist}_{\mathbb T}(t,\{0,p\})\ge1/M .
 \label{wav:smooth}
\end{equation}
Indeed, two successive shifts of circle distance less than $1/(2M)$ each
cannot change the indicator at any such point. The error in the average
is bounded by
\begin{equation}
 2\int_{\operatorname{dist}_{\mathbb T}(h,0)\ge1/(2M)}F_D(h)\,dh
 \longrightarrow 0 .
 \label{wav:kernel-tail}
\end{equation}
Here $M$ is fixed. For example, the formula
$F_D(h)=\sin^2(\pi D h)/(D\sin^2(\pi h))$ away from integers gives this
convergence directly. Also take $D$ large enough that $s=(1-1/D)^2/2$
is at least $1/4$.

If $W_v^-=1$, then by \eqref{wav:bin-error} the true difference lies inside
$[0,p)$ at distance at least $1/M$ from the jumps. Thus
$\psi(\theta_v)\ge1-\delta$. If $W_v^+=0$, the true difference is outside
$[0,p)$ at distance at least $1/M$ from the jumps, giving
$\psi(\theta_v)\le\delta$. A single such failure bounds the full product by
$\delta$. Using \eqref{wav:weight} gives
\begin{align}
 0\le H_k&\le m_k^++\delta
                  &&\text{on }\mathbb R^2, \label{wav:H-upper}\\
 H_k&\ge (1-\varepsilon)(1-\delta)^n\ge 1-2\varepsilon
                  &&\text{on }Q_0\cap\{m_k^-=1\}. \label{wav:H-lower}
\end{align}
For the last inequality use $(1-\delta)^n\ge1-n\delta$.

Finally choose $N$ large enough that the total absolute error at any one
scale pair in \eqref{wav:coefficient}, including both harmonics if necessary,
is at most $\delta|a_k|$. This is possible because all the data on which the
error constant depends have already been chosen. At each of the four leading
types we have
\begin{equation}
 \left|
 \frac{|\langle B_a,v_R\rangle|}{\sqrt{|R|}}
   -\frac{s}{2}|a_k| H_k(z_R)\right|\le\delta|a_k| .
 \label{wav:lead-estimate}
\end{equation}
At each of the other three types the normalized absolute coefficient is at
most $\delta|a_k|$. These are the estimates we will sum.

\section{The continuous BMO norms and the test on one leaf}\label{wav:normsection}
\subsection{The product BMO calculation}

\subsubsection*{An upper bound on every open set}

Fix an open set $\Omega$ of finite positive area and just one of the four
types in \eqref{wav:leading}. For a leaf $k$ let $E_k^+$ be the union of
the $k$-tiles of this type contained in $\Omega$ on which $m_k^+=1$.
In a unit square $Q$ with integer corners, the packing lemma gives
\begin{equation}
 \sum_{k\in\mathcal L}|a_k|^2|E_k^+\cap Q|
 \le \rho_{p_+}(a)|\Omega\cap Q|.
 \label{wav:packing-local}
\end{equation}
Each tile is contained in one unit square, since its sides are dyadic and
shorter than one. Summing over the unit squares gives
\begin{equation}
 \sum_{k\in\mathcal L}|a_k|^2|E_k^+|\le \rho_{p_+}(a)|\Omega|.
 \label{wav:packing-global}
\end{equation}
On the tiles making up $E_k^+$, \eqref{wav:lead-estimate} and $H_k\le1$
give a bound $(s/2+\delta)|a_k|$ for the normalized absolute coefficient.
After squaring and multiplying by the area of each tile, the contribution
from all these tiles is bounded by
\begin{equation}
 (s/2+\delta)^2\sum_{k\in\mathcal L}|a_k|^2|E_k^+|
 \le (s/2+\delta)^2\rho_{p_+}(a)|\Omega|.
 \label{wav:good}
\end{equation}

On the remaining tiles of this type in $\Omega$, \eqref{wav:H-upper}
gives $H_k(z_R)\le\delta$. The normalized absolute coefficient is at most
$(s\delta/2+\delta)|a_k|\le2\delta|a_k|$. For each fixed leaf its tiles
of this type are disjoint. Their total area in $\Omega$ is at most
$|\Omega|$. Even if we count that area once for every leaf, we obtain
the following bound for the remaining contribution,
\begin{equation}
 4\delta^2\sum_{k\in\mathcal L}|a_k|^2|\Omega|
 \le4\delta^2 q^{n-1}A^2|\Omega|
 \le4\varepsilon A^2|\Omega| .
 \label{wav:bad}
\end{equation}
Here $A=\max_k|a_k|$. For each of the three types in \eqref{wav:other},
the same area argument with the coefficient bound $\delta|a_k|$ gives
at most $\varepsilon A^2|\Omega|$. Adding all seven contributions yields
\begin{equation}
 \frac{\mathcal E(\Omega)}{|\Omega|}
 \le4(s/2+\delta)^2\rho_{p_+}(a)+19\varepsilon A^2 .
 \label{wav:sum-upper}
\end{equation}

\subsubsection*{Returning to the original probability}

Recall the meaning of the probability in the definition of $\rho_z$.
Write $\mathbb P_z(U_F)$ for the chance that some path of $F$ survives
when the vertex tests are independent with probability $z$. Then
\begin{equation}
 \rho_z(a)=
 \max_{\varnothing\ne F\subseteq\mathcal L}
 \frac{z^n\sum_{k\in F}|a_k|^2}{\mathbb P_z(U_F)} .
 \label{wav:rho}
\end{equation}
For comparison only, take independent uniform random numbers on $[0,1]$,
one for each vertex, and declare a test successful when its number is less
than $z$. Increasing $z$ can only add surviving paths. For each $F$ we
therefore have
\begin{equation}
 \mathbb P_{p_-}(U_F)\le\mathbb P_p(U_F)\le\mathbb P_{p_+}(U_F).
 \label{wav:monotone}
\end{equation}
Use the last inequality in the denominator of \eqref{wav:rho} before
maximizing. This gives
\begin{equation}
 \rho_{p_+}(a)\le (p_+/p)^n\rho_p(a).
 \label{wav:compare}
\end{equation}
Both probability ratios are close to one even after taking the $n$th power,
\begin{align}
 1\le (p_+/p)^n&=(1+4q/M)^n\le e^{4nq/M}\le e^{4\varepsilon},
 \label{wav:ratio-plus}\\
 1\ge (p_-/p)^n&=(1-4q/M)^n\ge 1-4nq/M\ge 1-4\varepsilon .
 \label{wav:ratio-minus}
\end{align}
A singleton in \eqref{wav:rho} gives $\rho_p(a)\ge A^2$. Since
$s\ge1/4$ and $\delta\le\varepsilon$, we may absorb the last term of
\eqref{wav:sum-upper} into the error and conclude that
\begin{equation}
 \frac{\mathcal E(\Omega)}{|\Omega|}
 \le (1+O(\varepsilon))s^2\rho_p(a).
 \label{wav:product-upper}
\end{equation}
The factor $s^2$ comes from four contributions of size $(s/2)^2$.

\subsubsection*{A set giving the reverse bound}

For any nonempty family $F$ define
\begin{equation}
 U_F^-=\bigcup_{k\in F}\{z\in Q_0:m_k^-(z)=1\}.
 \label{wav:union}
\end{equation}
For each $k\in F$ and each leading type, all the successful inner tiles
in $Q_0$ are contained in $U_F^-$. Their total area for that leaf and that
type is $p_-^n$. On each of these tiles, \eqref{wav:H-lower} and
\eqref{wav:lead-estimate} imply
\begin{equation}
 \frac{|\langle B_a,v_R\rangle|}{\sqrt{|R|}}
 \ge |a_k|\bigl((s/2)(1-2\varepsilon)-\delta\bigr)
 \ge (s/2)|a_k|(1-2\varepsilon-2\delta/s).
 \label{wav:coef-lower}
\end{equation}
We may take $\varepsilon$ small enough that the last factor is positive.
Squaring, multiplying by the tile areas and summing over the four leading
types and all $k\in F$ gives
\begin{equation}
 \mathcal E(U_F^-)
 \ge (1-O(\varepsilon))s^2 p_-^n\sum_{k\in F}|a_k|^2 .
 \label{wav:inner}
\end{equation}
This is a sum over distinct wavelet indices, even when some of the sets
covered by the tiles overlap.

Now choose $F$ maximizing \eqref{wav:rho} at $z=p$. The area of $U_F^-$
is $\mathbb P_{p_-}(U_F)$, so by \eqref{wav:monotone} it is at most
$\mathbb P_p(U_F)$. Although $U_F^-$ is a union of half-open rectangles,
we can choose open sets containing it with areas arbitrarily close to its
area. None of the coefficients counted in \eqref{wav:inner} is lost in
passing to such an open set. Consequently
\begin{align}
 \|B_a\|_{\mathrm{BMO}_{\mathrm{prod}}}^2
 &\ge \frac{\mathcal E(U_F^-)}{|U_F^-|}
 \ge (1-O(\varepsilon))s^2
      \frac{p_-^n\sum_{k\in F}|a_k|^2}{\mathbb P_p(U_F)}
 \label{wav:lower-product-a}\\
 &=(1-O(\varepsilon))s^2(p_-/p)^n\rho_p(a).
 \label{wav:lower-product-b}
\end{align}
Together with \eqref{wav:ratio-minus} and \eqref{wav:product-upper} this
proves
\begin{equation}
 \|B_a\|_{\mathrm{BMO}_{\mathrm{prod}}}^2
 =(1+O(\varepsilon))s^2\rho_p(a).
 \label{wav:product}
\end{equation}

\subsection{The rectangular BMO calculation}

\subsubsection*{How much can a box know about two different paths?}

Fix a dyadic box $Q$. If a side is longer than one, split that side at
integer points. Each contributing tile lies in just one resulting box,
so a bound proportional to area on each piece sums to the same bound on
$Q$. We can therefore suppose that $Q$ lies in a unit square.

Fix one leading type. Call a leaf \emph{eligible} if both of its tile sides
for that type are no longer than the corresponding sides of $Q$. An
ineligible leaf has no tile contained in $Q$. For an eligible leaf the
tiles that meet $Q$ tile it exactly, by dyadic nesting in each coordinate.

When there is at most one eligible leaf, the weighted area of its successful
outer tiles is at most $A^2|Q|$. Otherwise, let $k_1$ be the first and
$k_2$ the last eligible leaf in the horizontal order. Let $u$ be their last
common ancestor and put
\begin{equation}
 t=n-\operatorname{lev}(u).
 \label{wav:t}
\end{equation}
All the leaves of the subtree of $u$ are consecutive in horizontal order,
so every eligible leaf lies in that subtree. It has $q^t$ leaves.

Suppose $k_1$ and $k_2$ lie below children numbered $i_1<i_2$ in horizontal
order. Consider any vertex $v$ strictly below $u$, in the subtree of
child $i$. There are two possibilities.

\begin{itemize}
 \item If $i>i_1$, then $v$ comes after the carrier of $k_1$ in the
 horizontal list. Since $k_1$ is eligible, the horizontal side of $Q$
 prescribes at most as many digits as a $k_1$-tile. By
 \eqref{wav:off-path-start} the entire horizontal bin of $v$ is free.
 \item If $i\le i_1$, then $i<i_2$. In the reverse vertical order, $v$
 comes after the carrier of $k_2$. Since $k_2$ is eligible, the entire
 vertical bin of $v$ is free.
\end{itemize}

Thus the uniform measure on $Q$ leaves at least one full bin free at every
vertex strictly below $u$. The argument for \eqref{wav:conditional}
gives independence for these tests with probability $p_+$ each. For
one eligible path there are $t$ of them. Ignoring all tests through $u$
can only increase the fraction of the box on which the path succeeds.
It follows that
\begin{equation}
 |Q\cap\{m_k^+=1\}|\le p_+^t|Q|
 \quad\text{for every eligible }k .
 \label{wav:rect-fraction}
\end{equation}
Summing over at most $q^t$ leaves gives
\begin{equation}
 \sum_{k\ \mathrm{eligible}} |a_k|^2|Q\cap\{m_k^+=1\}|
 \le (qp_+)^t A^2|Q|\le e^{4\varepsilon}A^2|Q|,
 \label{wav:rect-packing}
\end{equation}
since $qp_+=p_+/p$ and $t\le n$. This last estimate also covers the case
of at most one eligible leaf.

Use \eqref{wav:rect-packing} in place of \eqref{wav:packing-global} for
the successful outer tiles. The error estimate \eqref{wav:bad} and the
three estimates for the other types use only disjointness within one
tiling and therefore stay the same. We obtain
\begin{equation}
 \frac{\mathcal E(Q)}{|Q|}
 \le 4(s/2+\delta)^2 e^{4\varepsilon}A^2+19\varepsilon A^2
 \le (1+O(\varepsilon))s^2 A^2 .
 \label{wav:rect-upper}
\end{equation}

\subsubsection*{A single box carrying all four leading types}

If $A=0$ the symbol is zero. Otherwise choose a leaf $k$ for which
$|a_k|=A$. In $Q_0$ the set where $m_k^-=1$ has positive area $p_-^n$.
The two prefixes of depths $b(i(k)+1)$ and $b(j(k)+1)$ already determine
all the path bins by \eqref{wav:path-ends}. Thus the successful set is a
union of dyadic boxes of side lengths $1/\lambda_k$ and $1/\mu_k$.
Choose one such box $Q_*$.

For example, the first leading type in \eqref{wav:leading} divides $Q_*$
into two equal vertical strips, and the third divides it into four columns
and two rows. Each of the four types tiles $Q_*$ and contributes total
tile area $|Q_*|$. Apply \eqref{wav:coef-lower} to every tile. Keeping
only these coefficients of this one leaf gives
\begin{equation}
 \mathcal E(Q_*)\ge
 4(s/2)^2 A^2(1-2\varepsilon-2\delta/s)^2|Q_*|.
 \label{wav:rect-lower}
\end{equation}
Combining the two bounds gives
\begin{equation}
 \|B_a\|_{\mathrm{BMO}_{\mathrm{rect}}}^2
 =(1+O(\varepsilon))s^2 A^2 .
 \label{wav:rect}
\end{equation}
The errors in \eqref{wav:product} and \eqref{wav:rect} are uniform in $a$.
The choices needed for a given error may depend on the tree. Letting
$\varepsilon$ tend to zero and $D$ tend to infinity gives $s^2\to 1/4$,
which accounts for the factor $1/4$ in both assertions of
Theorem~\ref{ang:main}.

\subsection{Testing the Hilbert commutator on the same leaf}
\label{wav:op}

We keep the leaf $k$ with $|a_k|=A>0$ and take $z_0=(x_0,y_0)$ in the
box $Q_*$. We will construct a unit vector $f$ for which the integral
$\int B_a f^2$ detects just the positive first harmonic of this leaf.

\subsubsection*{The location of the test in frequency space}

Let $\phi$ be a real Schwartz function on the plane with $\|\phi\|_2=1$
and $\operatorname{supp}\widehat\phi\subset[-1/16,1/16]^2$. One obtains
such a function by taking the inverse transform of a nonzero real even
smooth bump supported in this square and normalizing in $L^2$. Define
\begin{align}
 \Phi(x,y)&=(\lambda_k\mu_k)^{1/2}
       \phi\bigl(\lambda_k(x-x_0),\mu_k(y-y_0)\bigr),
 \label{wav:packet}\\
 f(x,y)&=\Phi(x,y)e(-\omega_k(x,y)/2).
 \label{wav:test}
\end{align}
The factor in front of $\phi$ compensates for the Jacobian in the squared
norm, and the exponential has modulus one. Thus $\|f\|_2=\|\Phi\|_2=1$.
The rescaling multiplies the two frequency widths by $\lambda_k,\mu_k$,
and the exponential shifts the center by $(-\lambda_k/2,-\mu_k/2)$.
Consequently
\begin{equation}
 \operatorname{supp}\widehat f
 \subset [-9\lambda_k/16,-7\lambda_k/16]\times
         [-9\mu_k/16,-7\mu_k/16].
 \label{wav:test-support}
\end{equation}
Both coordinates are negative. The Fourier transform of $f^2$ is
$\widehat f*\widehat f$, so adding two copies of the preceding rectangle
gives
\begin{equation}
 \operatorname{supp}\widehat{f^2}
 \subset [-9\lambda_k/8,-7\lambda_k/8]\times
         [-9\mu_k/8,-7\mu_k/8].
 \label{wav:test-square}
\end{equation}

\subsubsection*{The factor four and the surviving exponential}

Under our multiplier convention a negative frequency has Hilbert
eigenvalue $+i$. Hence $f=P^H_{++}f$ and
$\overline f=P^H_{--}\overline f$. Since the inner product is linear
in its first argument, \eqref{sib:block} yields
\begin{equation}
 \int_{\mathbb R^2}(C_{B_a}^H f)f
 =\langle C_{B_a}^H f,\overline f\rangle
 =-4\langle B_a f,\overline f\rangle
 =-4\int_{\mathbb R^2} B_a f^2 .
 \label{wav:test-block}
\end{equation}
In the last integral a frequency of $B_a$ can contribute only if its
negative belongs to the support in \eqref{wav:test-square}. This follows
from $\int B_a f^2=\int\widehat B_a(\xi,\zeta)\widehat{f^2}(-\xi,-\zeta)
\,d\xi\,d\zeta$.

The required horizontal frequencies lie in $[7\lambda_k/8,9\lambda_k/8]$.
By \eqref{wav:band}, for large $N$ the horizontal half-width around each
center of a leaf $l$ is less than $\lambda_l/8$. Negative centers cannot
contribute, and the center $2\lambda_k$ is too large. If $l\ne k$, then
either $\lambda_l\le \lambda_k/N$ or $\lambda_l\ge N\lambda_k$. In the
first case even the largest possible positive frequency is at most
$(2+1/8)\lambda_k/N$. In the second case the smallest positive frequency
is at least $(1-1/8)N\lambda_k$. Both cases miss the required interval.
This leaves just the term $s a_k H_k e(\omega_k)/(2i)$ in the symbol.

Since $f^2=\Phi^2 e(-\omega_k)$, the exponentials cancel and we obtain
\begin{equation}
 \int_{\mathbb R^2} B_a f^2
 =\frac{s a_k}{2i}\int_{\mathbb R^2} H_k\Phi^2 .
 \label{wav:survivor}
\end{equation}
Both $H_k$ and $\Phi^2$ are nonnegative. The function $\Phi^2$ has
integral one. By \eqref{wav:derivatives}, changing variables as in
\eqref{wav:packet} gives
\begin{equation}
 \left|\int_{\mathbb R^2} H_k\Phi^2-H_k(z_0)\right|
 \le\frac{C}{N}\int_{\mathbb R^2}(|\alpha|+|\beta|)
                 \phi(\alpha,\beta)^2\,d\alpha\,d\beta=O(1/N).
 \label{wav:test-error}
\end{equation}
In particular no assumption about support of $\Phi$ inside $Q_*$ is
needed. Only its center was required to be in that box.

Finally, by Cauchy--Schwarz and $\|f\|_2=\|\overline f\|_2=1$,
\begin{align}
 \|C_{B_a}^H\|
 &\ge \left|\int_{\mathbb R^2}(C_{B_a}^H f)f\right|
 =4\left|\int_{\mathbb R^2} B_a f^2\right| \label{wav:test-op-a}\\
 &=2sA\bigl(H_k(z_0)+O(1/N)\bigr)
 \ge 2sA(1-2\varepsilon-C'/N) . \label{wav:test-op-b}
\end{align}
Here we used \eqref{wav:H-lower} on $Q_*$. For example, we can arrange
$2s\ge3/4$ by increasing $D$ and $1-2\varepsilon-C'/N\ge 2/3$ by
taking $N$ sufficiently large after $D$. Hence
\begin{equation}
 \|C_{B_a}^H\|\ge A/2 .
 \label{wav:op-lower}
\end{equation}
This proves the remaining operator inequality in Theorem~\ref{ang:main}.
The input constructed here can depend on the maximizing leaf. The estimates
used to choose the symbol hold for all the leaves simultaneously.

\section{Testing the planar commutator on its symbol}
\label{test:start}

\subsection{What remains to be computed?}

In the preceding test we chose a single leaf and built an input concentrated
near its frequencies. We now give every leaf weight one and take the
whole symbol as input. Write $B=B_n=B_{\mathbf1}$. From \eqref{tr:symbol}
we have
\begin{equation}
 B=s\,w\sum_{k\in\mathcal L}m_k^D
           \bigl(\sin(2\pi\omega_k)+\sin(4\pi\omega_k)\bigr).
 \label{test:B}
\end{equation}
Recall that $\theta_v=N^{i(v)}x-N^{j(v)}y$ is a difference of vertex
phases, while $\omega_k=\lambda_k x+\mu_k y$ is a sum of carrier phases.
The distinction between a difference and a sum determines which
quadrant will contain each term.

Let $P_+$ be the orthogonal projection obtained by restricting the
Fourier transform to $\xi_1>0,\xi_2>0$. By \eqref{intro:H} it equals
$P^H_{--}$. In this section $G_k$ will denote the positive-frequency
part of the planar summand for $k$. The earlier Haar functions with that
letter have finished their role. Put
\begin{equation}
 G_k=\frac{s}{2i}\,w m_k^D\bigl(e(\omega_k)+e(2\omega_k)\bigr),
 \qquad G=\sum_{k\in\mathcal L}G_k .
 \label{test:G}
\end{equation}
Since $\sin(2\pi t)=(e(t)-e(-t))/(2i)$ and the amplitudes are real,
$B=G+\overline G$. We will check that $G=P_+B$, compute $\|B\|_2^2$,
and then compute the part of $|G|^2$ that $P_+$ retains.

\subsection{A rule for deciding the sign of a product}

Fix the tree and the parameters $L,D$. The function $w$ has bounded
Fourier support. Indeed, the two periodic factors in \eqref{tr:window}
are finite sums of exponentials, and multiplication by each exponential
translates the bounded Fourier support of the scaled Schwartz factor.
The Fourier transform of a product is the convolution of the transforms,
so the possible frequencies add. Choose a finite number $R_*$ such that
\begin{equation}
 \operatorname{supp}\widehat{w^j}\subset[-R_*,R_*]^2,
 \qquad j=1,2,3,4 .
 \label{test:slow}
\end{equation}
This number may depend on $L,D$ and the initial choice of $\eta$. It is
fixed before $N$ is increased.

Expand any product of at most four of the terms in \eqref{test:G} and
their conjugates. Apart from the factor $w^j$ and scalar coefficients,
each term is an exponential. In either coordinate its frequency has the form
\begin{equation}
 \gamma=\sum_{a=1}^{r} c_a N^a,\qquad
 c_a\in\mathbb Z,\qquad |c_a|\le C_D:=4D+8 .
 \label{test:frequency}
\end{equation}
The index $a$ here runs over positions on one list. Each profile $\psi$
has degree at most $D-1$, and each carrier has harmonic number at most
two. Adding at most four contributions gives the indicated bound.
Contributions at the same position must first be combined, since some
may cancel.

If $a_*$ is the largest index with $c_{a_*}\ne0$, the preceding powers satisfy
\begin{equation}
 \left|\sum_{a<a_*}c_aN^a\right|
 \le C_D\sum_{a=1}^{a_*-1}N^a
 \le\frac{C_D}{N-1}N^{a_*}.
\end{equation}
Since $|c_{a_*}|\ge1$ and $N^{a_*}\ge N$, we can choose $N$ so large that
\begin{equation}
 \frac{C_D}{N-1}+\frac{R_*}{N}<\frac12.
 \label{test:gap}
\end{equation}
Even after adding any $\xi$ with $|\xi|\le R_*$, the number $\gamma+\xi$
has the sign of $c_{a_*}$ and absolute value at least $N^{a_*}/2$.

There are three consequences.
\begin{enumerate}[leftmargin=2em]
\item The last nonzero position determines the sign separately in each
coordinate. For $G_k$ the carrier comes after all vertices on its path
in both lists. The carrier coefficients are positive. Hence $G_k$ is
supported in the positive quadrant in frequency, and $\overline{G_k}$
in the negative one. It follows that
\begin{equation}
 P_+B=G,\qquad \|B\|_2^2=\|G\|_2^2+\|\overline G\|_2^2=2\|G\|_2^2 .
 \label{test:positive}
\end{equation}
\item If there is any nonzero combined position in either coordinate,
the corresponding Fourier support misses the origin. Such a term has
integral zero, since the integral is the Fourier transform at zero.
\item To check two terms for orthogonality, multiply the first by the
conjugate of the second and integrate. Any surviving nonzero position
in their frequency difference forces this integral to vanish.
This is why we arranged separation through fourth powers, even though
we are computing a squared norm. The output against the symbol is
already quadratic in the symbol.
\end{enumerate}

\subsection{The two scalar integrals associated with the profile}

For $j=2,4$ define
\begin{equation}
 p_j=\int_{\mathbb T}\psi(t)^j\,dt,\qquad
 T_j=q^{n-1}p_j^{\,n}.
 \label{test:T}
\end{equation}
Here $p_j$ is the mean of the $j$th power. Raising the mean of $\psi$
to the $j$th power would give a different quantity. At fixed tree,
$0\le\psi\le1$ and $\psi$ tends to $\one_{[0,p)}$ away from the two
endpoints as $D\to\infty$. Therefore dominated convergence gives
\begin{equation}
 p_j\longrightarrow p,\qquad
 \frac{T_j}{p}=\frac{q^{n-1}p_j^n}{q^{n-1}p^n}
      =\left(\frac{p_j}{p}\right)^n\longrightarrow1 .
 \label{test:Tlimit}
\end{equation}
This is a limit taken with $n$ fixed. For instance, it suffices to make
$|p_j/p-1|\le\varepsilon/(2n)$ for both $j$ to have
$T_j/p=1+O(\varepsilon)$. This enlargement of $D$ precedes the final
choice of $N$.

We next prove the exact identity
\begin{equation}
 \int_{\mathbb R^2} w^j(m_k^D)^j
    =p_j^n\int_{\mathbb R^2} w^j,\qquad j=2,4.
 \label{test:average}
\end{equation}
Expand the finite Fourier series of $\psi^j$ in each of the $n$ factors.
The coefficient at index zero is exactly $p_j$. A choice of indices
$(a_v)_{v\in[k]}$ produces the exponential
\begin{equation}
 e\left(\sum_{v\in[k]} a_v N^{i(v)}x-
         \sum_{v\in[k]} a_v N^{j(v)}y\right).
 \label{test:vertexmode}
\end{equation}
In $j(v)$ the letter $j$ denotes the vertical position of $v$, independently
of the exponent in \eqref{test:average}. Different vertices occupy
different positions in each list. By \eqref{test:gap}, if any $a_v$
is nonzero, the integral against $w^j$ vanishes. The choice $a_v=0$
at every vertex gives a product of $n$ constant coefficients $p_j$.
This proves \eqref{test:average}.

\subsection{The norm of the input}

For a fixed leaf, the two harmonics are orthogonal. Their frequency
difference has a nonzero carrier coefficient, which cannot be cancelled
by a vertex on the path. For distinct leaves, their carriers are at
different positions, so the same argument proves orthogonality between
all terms from different leaves. There are two equally large terms per
leaf in $G$. By \eqref{test:average},
\begin{align}
 \|G\|_2^2
  &=\frac{s^2}{4}\sum_{k\in\mathcal L}
       \left(\int w^2(m_k^D)^2+\int w^2(m_k^D)^2\right)\\
  &=\frac{s^2}{2}\,q^{n-1}p_2^n\int w^2
   =\frac{s^2}{2}\,T_2\int w^2.
\end{align}
All integrals without a domain in this calculation are over $\mathbb R^2$.
Combining with \eqref{test:positive} gives the input norm in the form
\begin{equation}
 \|B\|_2^2=s^2 T_2\int w^2=(1+O(\varepsilon))s^2p .
 \label{test:energy}
\end{equation}

\subsection{Why two different leaves cannot contribute to the projection}

Write out the square before projecting,
\begin{equation}
 |G|^2=\sum_k|G_k|^2+\sum_{k\ne l}G_k\overline{G_l}.
\end{equation}
Suppose $k<l$ in the horizontal list. In $G_k\overline{G_l}$ the later
horizontal carrier belongs to $l$ and has a negative sign because of the
conjugation. In the vertical list the later carrier belongs to $k$ and
has a positive sign. Every vertex factor belongs to a path preceding
its own carrier. Thus the last positions give a negative horizontal
frequency and a positive vertical one. When $l<k$ both signs reverse.
In neither case can both frequencies be positive. Consequently
\begin{equation}
 P_+(G_k\overline{G_l})=0\quad(k\ne l),\qquad
 P_+|G|^2=\sum_k P_+|G_k|^2 .
 \label{test:off}
\end{equation}
The products need not vanish as functions. The projection removes them.

\subsection{What the two harmonics leave on a single path}

For $z=e(\omega_k)$ we have $|z|=1$. Direct multiplication gives
\begin{equation}
 (z+z^2)(\overline z+\overline z^{\,2})
 =1+\overline z+z+1=2+z+\overline z.
\end{equation}
It follows that
\begin{equation}
 |G_k|^2=\frac{s^2}{4}w^2(m_k^D)^2
       \bigl(2+e(\omega_k)+e(-\omega_k)\bigr).
 \label{test:beat}
\end{equation}
Consider the three terms separately.
\begin{enumerate}[leftmargin=2em]
\item With $e(\omega_k)$ the last position in each coordinate is a
positive carrier. The projection keeps the whole term.
\item With $e(-\omega_k)$ both last positions are negative carriers.
The projection removes the whole term.
\item The constant $2$ leaves only the vertex factors and $w^2$.
Every nonconstant mode of $(m_k^D)^2$ has the form
\eqref{test:vertexmode}. The vertices on one path occur in the
same order in both lists. Hence the last vertex $v$ with $a_v\ne0$
is the same for $x$ and $y$. The coefficients there are $a_v$ and
$-a_v$, so the signs are opposite. The factor $w^2$ cannot change
these signs. Only the all-zero choice survives this argument, and
its coefficient is $p_2^n$. We still have to project $w^2$ itself.
\end{enumerate}
Adding over $q^{n-1}$ leaves now gives
\begin{equation}
 P_+|G|^2
   =\frac{s^2}{2} T_2 P_+(w^2)
     +\frac{s^2}{4}\sum_{k\in\mathcal L}w^2(m_k^D)^2e(\omega_k).
 \label{test:projected}
\end{equation}
This calculation explains the second harmonic. In $|z|^2$ alone the
factor $z$ disappears. In $|z+z^2|^2$, multiplying $z^2$ by $\overline z$
brings back exactly the first harmonic.

\subsection{The norm of the output}

The first term of \eqref{test:projected} has frequencies bounded by
$R_*$. Each term of the sum has a carrier beyond that range. Distinct
terms of the sum are mutually orthogonal by the frequency difference
argument following \eqref{test:gap}. Since $|e(\omega_k)|=1$,
\begin{align}
 \bigl\|P_+|G|^2\bigr\|_2^2
   &=\frac{s^4}{4}T_2^2\|P_+(w^2)\|_2^2
     +\frac{s^4}{16}\sum_k\int w^4(m_k^D)^4\\
   &=\frac{s^4}{4}T_2^2\|P_+(w^2)\|_2^2
     +\frac{s^4}{16}T_4\int w^4 .
 \label{test:projectednorm}
\end{align}
In the last line we used \eqref{test:average} with $j=4$.

We can now apply the block identity \eqref{sib:block}. For the positive
frequency output, the opposite input projection selects $\overline G$.
The product of two functions with both frequencies negative still has
both frequencies negative, because frequency supports add under
multiplication. In particular $P_+(\overline G^{\,2})=0$. Therefore
\begin{align}
 P_+ C_B^H B
   &=-4P_+\bigl(B\,\overline G\bigr)\\
   &=-4P_+\bigl(|G|^2+\overline G^{\,2}\bigr)
     =-4P_+|G|^2.
 \label{test:output}
\end{align}
The input $B$ has no mixed-frequency components, so the opposite-block
rule leaves no mixed output. The negative-frequency output is the
complex conjugate of \eqref{test:output} since $B$ is real and $H$
preserves real functions. The two outputs are orthogonal and have equal
norms. This gives the factor $2\cdot4^2=32$,
\begin{equation}
 \|C_B^H B\|_2^2=32\bigl\|P_+|G|^2\bigr\|_2^2.
\end{equation}
This is precisely \eqref{strip:both} for the present choice of $G$.
Substitute \eqref{test:projectednorm} and divide by \eqref{test:energy}.
We obtain the identity corresponding to (9.2) of \cite{DYAD},
\begin{equation}
 \frac{\|C_B^H B\|_2^2}{\|B\|_2^2}
 =8s^2T_2\frac{\|P_+(w^2)\|_2^2}{\int w^2}
 +2s^2\frac{T_4}{T_2}\frac{\int w^4}{\int w^2}.
 \label{test:ratio}
\end{equation}
An orthogonal projection cannot increase an $L^2$ norm, so
$\|P_+(w^2)\|_2^2\le\int w^4$. As $0\le w\le1$, the first term is
between zero and $8s^2T_2=O(p)$. Since $p\le n^{-2}$ it tends to zero.
For the second term, \eqref{test:Tlimit} and \eqref{wav:weight} show that
both ratios tend to one as $\varepsilon\to0$ with the choices above.
Finally $s=(1-1/D)^2/2$ tends to $1/2$. Thus
\begin{equation}
 \lim_{n\to\infty}\frac{\|C_{B_n}^H B_n\|_2^2}{\|B_n\|_2^2}
    =0+2\left(\frac12\right)^2=\frac12.
 \label{test:limit}
\end{equation}
With only the first harmonic the second term in the calculation would
be absent. The term of order $p$ would be the only contribution.

\section{An almost maximizing open set and the final comparison}
\label{end:section}

\subsection{How much energy is retained by the cut?}

The preceding calculation used $B_n$ as input. The product BMO
definition involves the cut of $B_n$ to an open set. We need an open
set that is small enough to give nearly the largest possible energy
per unit area, and that retains nearly the entire $L^2$ energy.
Both requirements follow from the same choice of paths.

Let $U^-=U^-_{\mathcal L}$ be the union of all the successful inner
paths in $Q_0$, as in \eqref{wav:union}. The inner tests have probability
$p_-=p-4/M$. The existence of at least one surviving path is an increasing
event, meaning that changing failures to successes cannot destroy it.
The comparison in \eqref{wav:monotone} and the survival calculation give
\begin{equation}
 0<|U^-|=\mathbb P_{p_-}(U_{\mathcal L})
 \le\mathbb P_p(U_{\mathcal L})=pr_n .
 \label{end:area}
\end{equation}
For each $n$ choose an open set $V_n$ by outer regularity, with
\begin{equation}
 U^-\subset V_n,\qquad |V_n|\le (1+\varepsilon)|U^-|.
 \label{end:open}
\end{equation}
Set $F_n=(B_n)_{V_n}$. All indices counted for $U^-$ are still counted
for $V_n$. Taking $F=\mathcal L$ and $a_k=1$ in \eqref{wav:inner}, we get
\begin{align}
 \|F_n\|_2^2
 &\ge (1-O(\varepsilon))s^2 p_-^n q^{n-1}\\
 &=(1-O(\varepsilon))s^2p\,(p_-/p)^n
 \ge(1-O(\varepsilon))s^2p.
 \label{end:retained}
\end{align}
The last step uses \eqref{wav:ratio-minus}. The sum of squared
coefficients in the cut is at most the full energy in \eqref{test:energy}.
Thus $\|F_n\|_2^2/\|B_n\|_2^2\to1$. Since the discarded and retained
coefficients belong to disjoint subsets of an orthonormal basis,
\begin{equation}
 \frac{\|B_n-F_n\|_2^2}{\|B_n\|_2^2}
  =1-\frac{\|F_n\|_2^2}{\|B_n\|_2^2}
  \longrightarrow0 .
 \label{end:loss}
\end{equation}
This proves the approximation in $L^2$.

Next divide \eqref{end:retained} by the upper bound on the area in
\eqref{end:area}--\eqref{end:open}. The definition of the product norm
bounds the same quotient from above. Together these give
\begin{equation}
 (1-O(\varepsilon))\frac{s^2}{r_n}
 \le\frac{\|F_n\|_2^2}{|V_n|}
 \le\|B_n\|_{\BMO_{\mathrm{prod}}}^2
 =(1+O(\varepsilon))\frac{s^2}{r_n}.
 \label{end:squeeze}
\end{equation}
For the rightmost equality we used \eqref{wav:product} and the maximizing
identity $\rho_p(\mathbf1)=1/r_n$. Dividing through by the product norm
squared proves the first assertion in \eqref{ang:planecut}. This is
the precise sense in which $V_n$ is almost maximizing.

\subsection{Why the test is unchanged in the limit}

The symbol of the operator remains $B_n$. We change its input from
$B_n$ to $F_n$. Since the weights are all one, the upper bound
\eqref{tr:localized-bound} and \eqref{end:loss} imply
\begin{align}
 \left|\|C_{B_n}^H F_n\|_2-\|C_{B_n}^H B_n\|_2\right|
 &\le\|C_{B_n}^H(F_n-B_n)\|_2\\
 &\le64\|F_n-B_n\|_2=o(\|B_n\|_2).
\end{align}
We must also change the denominator. Since $\|F_n\|_2/\|B_n\|_2\to1$,
\begin{equation}
 \frac{\|C_{B_n}^H F_n\|_2}{\|F_n\|_2}
  =\frac{\|C_{B_n}^H B_n\|_2/\|B_n\|_2+o(1)}
         {\|F_n\|_2/\|B_n\|_2}
  \longrightarrow\frac{1}{\sqrt2}.
\end{equation}
Squaring gives the second limit in \eqref{ang:planetests}. In
particular this argument does not require a commutator norm estimate
with $F_n$ as the symbol.

\subsection{Choosing the parameters in an order that works for all weights}

There are several limits in the construction. We spell out how they
give one map $a\mapsto B_a$ for each tree. First fix $n$, a power of two
$q\ge n^2$ and $p=1/q$. Take a positive tolerance $\varepsilon=\varepsilon_n$
tending to zero, sufficiently small for the preceding estimates. For example
one can decrease the tolerances further so that $\varepsilon_n\le n^{-2}/100$.
The following choices are made for this fixed tree.
\begin{enumerate}[leftmargin=2em]
\item Choose $e_0$ small and then the integer $L$ large enough for the
unsmoothed localization in \eqref{wav:weight}. These parameters determine
the angular factor $g$. Proposition~\ref{ang:angularprop} applies
directly to this $g$ and the original strip indicators. By
\eqref{tr:smoothed-bound} its bound holds for every smoothing order $D$.
\item Choose a power of two $M$ divisible by $q$ and then $\delta>0$
such that
\begin{equation}
 nq/M\le\varepsilon,\qquad n\delta\le\varepsilon,\qquad
 q^{n-1}\delta^2\le\varepsilon.
\end{equation}
Here $M$ is the mesh parameter for the inner and outer strips. The
bound on $q^{n-1}\delta^2$ accounts for summing small squared errors over
all the leaves.
\item Increase the Fej\'er order $D$ until the smoothed $w$ has the
bounds \eqref{wav:weight}, the strip profile has the required accuracy
away from its endpoints, and $T_j/p=1+O(\varepsilon)$ for $j=2,4$.
Also require $|s-1/2|\le\varepsilon$. These are finitely many conditions
on a single sufficiently large integer.
\item The angular Fourier support is now finite. On the set of weights
with $A\le1$ all its coefficients are bounded uniformly. Choose the
finite matrix box for the upper estimate of Lemma~\ref{tr:period}
before choosing the planar frequencies.
\item Finally take one dyadic integer $N$ large enough for both substitutions,
the gap in the localization proof, the disjoint digit blocks, the
wavelet coefficient and test estimates, and \eqref{test:gap}. All of
these conditions hold for every sufficiently large dyadic $N$ once the
previous choices have been made.
\end{enumerate}
The same functions multiplying $a_k$ in \eqref{tr:symbol} now work for
all $a$ with $A\le1$. Scaling by $A$ handles every nonzero weight vector.
The zero vector gives zero. Thus the map is real linear and no choice
depends on the input to the commutator.

In particular \eqref{wav:product} and \eqref{wav:rect} give the two
asymptotic formulas with the desired constants,
\begin{align}
 \|B_a\|_{\BMO_{\mathrm{prod}}}^2
  &=(1+O(\varepsilon_n))s^2\rho_p(a)
    =(1+o(1))\frac{\rho_p(a)}4,\\
 \|B_a\|_{\BMO_{\mathrm{rect}}}^2
  &=(1+O(\varepsilon_n))s^2 A^2
    =(1+o(1))\frac{A^2}4 .
\end{align}
Together with \eqref{wav:op-lower}, \eqref{tr:comparison}, the two
estimates for the cut and the two normalized tests, this completes
the argument for Theorem~\ref{ang:main}.

\subsection{Comparing the two constructions}

\begin{corollary}[Corollary 9.1 of the manuscript]\label{end:corollary}
For the unit weights in the dyadic companion theorem and Theorem~\ref{ang:main},
\begin{equation}
 \frac{\|C^S_{b_n}\|}{\|b_n\|_{\BMO^d_{\mathrm{prod}}}}
 +\frac{\|C^H_{B_n}\|}{\|B_n\|_{\BMO_{\mathrm{prod}}}}
 =O(n^{-1/2}).
 \label{end:cor}
\end{equation}
\end{corollary}

\begin{proof}
Recall that $r_n^{-1}\sim n/2$. The squared product seminorms satisfy
\begin{equation}
 \|b_n\|_{\BMO^d_{\mathrm{prod}}}^2=\frac1{r_n}\sim\frac n2,
 \qquad
 \|B_n\|_{\BMO_{\mathrm{prod}}}^2
   =(1+o(1))\frac{1}{4r_n}\sim\frac n8 .
\end{equation}
Taking square roots, each denominator in \eqref{end:cor} grows like
a positive constant times $\sqrt n$. The two numerators are bounded
above by $24$ and $64$, respectively. Dividing proves the estimate.
\end{proof}

The distinction between the operator and a particular input can now
be seen numerically. In \eqref{sib:test} the squared dyadic test ratio
tends to $4$ because $(n+1)/q\to0$. In \eqref{test:limit} the squared
planar ratio tends to $1/2$. The upper bounds used in the corollary
come from estimates valid for every input.

\clearpage
\subsection{The lower bound referred to in the manuscript}

The final observation of \cite{DYAD} concerns the lower bound in
\cite[Theorem~1.2]{FL}. To see the precise issue, suppose one has a
constant $c>0$, independent of the symbol, for which
\begin{equation}
 c\,\|B\|_{\BMO_{\mathrm{prod}}}\le\|C_B^H\|
 \label{end:lower}
\end{equation}
on the real Schwartz functions, with the wavelet definition used here.
A fixed equivalent norm would only change $c$. Taking $B=B_n$ would
give
\begin{equation}
 0<c\le\frac{\|C_{B_n}^H\|}{\|B_n\|_{\BMO_{\mathrm{prod}}}}
       \longrightarrow0,
\end{equation}
which is impossible. Thus the planar conclusion of the manuscript
would contradict that lower estimate. This is the incompatibility
asserted in \cite{DYAD}. Section~\ref{strip:section} explains the
separate objection in \cite[\S10]{HTV} to the projection estimate
\eqref{strip:claim}. That objection alone does not imply
\eqref{end:cor}, which also needs an upper bound for every input.

\phantomsection

\end{document}